\documentclass[12pt]{amsart}

\usepackage{amsmath,amssymb,amsthm,mathtools}
\usepackage{enumitem}
\usepackage{mathrsfs}
\usepackage{xcolor}
\usepackage{aliascnt}
\definecolor{refblue}{RGB}{0,27,126}
\definecolor{citegreen}{RGB}{0,126,68}
\usepackage[
  colorlinks=true,
  linkcolor=refblue,
  citecolor=citegreen,
  urlcolor=purple,
  filecolor=purple]{hyperref}
\hypersetup{pdftitle={Quantitative conformal Steklov gaps and criticality with boundary densities},pdfauthor={Daguang Chen, Chengxi Yang}}
\usepackage[nameinlink,capitalize,noabbrev]{cleveref}
\usepackage{microtype}
\usepackage{needspace}
\usepackage[a4paper, left=2.7cm, right=2.7cm, top=2.5cm, bottom=2.5cm]{geometry}

\numberwithin{equation}{section}

\newtheorem{theorem}{Theorem}[section]

\newaliascnt{proposition}{theorem}
\newtheorem{proposition}[proposition]{Proposition}
\aliascntresetthe{proposition}

\newaliascnt{lemma}{theorem}
\newtheorem{lemma}[lemma]{Lemma}
\aliascntresetthe{lemma}

\newaliascnt{corollary}{theorem}
\newtheorem{corollary}[corollary]{Corollary}
\aliascntresetthe{corollary}

\theoremstyle{definition}
\newaliascnt{definition}{theorem}
\newtheorem{definition}[definition]{Definition}
\aliascntresetthe{definition}

\newaliascnt{remark}{theorem}
\newtheorem{remark}[remark]{Remark}
\aliascntresetthe{remark}

\crefname{theorem}{Theorem}{theorems}
\Crefname{theorem}{Theorem}{Theorems}
\crefname{proposition}{Proposition}{propositions}
\Crefname{proposition}{Proposition}{Propositions}
\crefname{lemma}{Lemma}{lemmas}
\Crefname{lemma}{Lemma}{Lemmas}
\crefname{corollary}{Corollary}{corollaries}
\Crefname{corollary}{Corollary}{Corollaries}
\crefname{definition}{Definition}{definitions}
\Crefname{definition}{Definition}{Definitions}
\crefname{remark}{Remark}{remarks}
\Crefname{remark}{Remark}{Remarks}

\newcommand{\R}{\mathbb R}
\newcommand{\B}{\mathbb B}
\newcommand{\dd}{\,d}
\newcommand{\dv}{\,dv}
\newcommand{\ds}{\,ds}
\newcommand{\eps}{\varepsilon}
\newcommand{\tr}{\operatorname{tr}}
\newcommand{\Span}{\operatorname{span}}
\newcommand{\Id}{\mathrm I}
\newcommand{\E}{\mathcal E}
\newcommand{\X}{\mathcal X}
\newcommand{\bs}{\overline{\sigma}}
\newcommand{\geuc}{g_{\B^n}}

\title[Conformal Steklov gaps and criticality]
{Quantitative conformal Steklov gaps and criticality with boundary densities}

\author{Daguang Chen}
\email{dgchen@tsinghua.edu.cn}
\author{Chengxi Yang}
\email{ycx24@mails.tsinghua.edu.cn}
\address{Department of Mathematical Sciences, Tsinghua University, Beijing 100084, P. R. China.}

\subjclass[2020]{Primary 35P15; Secondary 35J25, 58J50}
\keywords{Steklov eigenvalues, conformal spectrum, spectral optimization, boundary bubbling, spectral convergence}
\thanks{The authors were supported by NSFC grant No. 11831005 and NSFC-FWO W2521103.}
\date{December 10, 2026} 

\begin{document}

\begin{abstract}
    Let $(\Omega,g)$ be a compact connected smooth Riemannian manifold of dimension $n\geq2$ with nonempty smooth boundary. For the conformal class $[g]$, set $\bs_k^*(\Omega,[g])=\sup_{h\in[g]}\sigma_k(\Omega,h)|\partial\Omega|_h|\Omega|_h^{(2-n)/n}$. We prove
    \begin{equation*}
        \begin{aligned}
            \bs_k^*(\Omega,[g])^{n/2} &\geq \bs_\ell^*(\Omega,[g])^{n/2}+(k-\ell)n^{n/2}\omega_n,\qquad &&k\geq\ell\geq0,\\
            \bs_k^*(\Omega,[g])       &\geq n\omega_n^{2/n}k^{2/n}, &&k\geq1,
        \end{aligned}
    \end{equation*}
    where $\omega_n$ is the volume of the Euclidean unit ball. In particular, 
    \begin{equation*}
        \bs_k^*(\Omega,[g])>\bs_{k-1}^*(\Omega,[g])
    \end{equation*}
    for every $k\geq1$, answering Open Question~5.56 of Colbois, Girouard, Gordon, and Sher \cite{ColboisGirouardGordonSher2024}. Moreover, these estimates extend the surface bounds of Petrides \cite{Petrides2019} to higher dimensions. The lower bound has the optimal growth order $k^{2/n}$ and, in dimension two, is optimal over the conformal classes of each fixed surface by a result of Medvedev \cite{Medvedev2022}. On the Euclidean ball, we obtain the exact value 
    \begin{equation*}
        \bs_2^*(\B^n,[\geuc])=2^{2/n}n\omega_n^{2/n}
    \end{equation*} 
    and show that no smooth conformal metric with a positive smooth boundary density attains it.

    We also prove that a metric $h$ is critical for the mixed-normalized $k$th Steklov eigenvalue if and only if $(h,1)$ is a critical metric--density pair. The equivalence holds for both unrestricted and conformal variations at every positive index, including indices strictly inside a multiplicity block. This answers Open Question~5.55 in Colbois, Girouard, Gordon, and Sher's survey \cite{ColboisGirouardGordonSher2024} without an adjacent spectral gap assumption.
\end{abstract}

\maketitle

\section{Introduction}
Let $(\Omega,g)$ be a compact connected smooth Riemannian manifold of dimension $n\geq2$ with nonempty smooth boundary. For a smooth metric $g$ on $\Omega$, let $dv_g$ and $ds_g$ denote its volume element and induced boundary area element, and write $|\Omega|_g$ and $|\partial\Omega|_g$ for its volume and boundary area. The Steklov eigenvalue problem on $(\Omega,g)$ is
\begin{equation*}
    \begin{cases}
        \ \Delta_gu=0,&\text{in }\Omega,\\
        \ \partial_{\nu_g}u=\sigma u,&\text{on }\partial\Omega,
    \end{cases}
\end{equation*}
where $u\not\equiv0$ and $\nu_g$ is the outward unit normal. Its eigenvalues, indexed from zero and counted with multiplicity, satisfy
\begin{equation*}
    0=\sigma_0(\Omega,g)<\sigma_1(\Omega,g)\leq\sigma_2(\Omega,g)\leq\cdots\to+\infty.
\end{equation*}

Write $[g]=\{f^2g:f\in C^\infty(\Omega),\ f>0\}$ for the conformal class of $g$. Following Fraser and Schoen \cite{FraserSchoen2011} and Karpukhin and M\'etras \cite{KarpukhinMetras2022}, we use the mixed normalization and define its conformal supremum by
\begin{equation}\label{eq:conformal-spectrum}
    \bs_k(\Omega,h)=\sigma_k(\Omega,h)|\partial\Omega|_h|\Omega|_h^{(2-n)/n},\qquad \bs_k^*(\Omega,[g])=\sup_{h\in[g]}\bs_k(\Omega,h).
\end{equation}
This normalization is invariant under constant rescaling of $h$ and reduces to multiplication by boundary length when $n=2$.

For a smooth positive density $\rho$ on $\partial\Omega$, the weighted Steklov problem replaces the boundary condition by $\partial_{\nu_h}u=\sigma\rho u$. We denote its eigenvalues by $\sigma_k(\Omega,h,\rho)$ and use the corresponding normalization
\begin{equation*}
    \bs_k(\Omega,h,\rho)=\sigma_k(\Omega,h,\rho)\left(\int_{\partial\Omega}\rho\ds_h\right)|\Omega|_h^{(2-n)/n}.
\end{equation*}
We write $\B^n$ for the Euclidean unit ball, $\geuc$ for its Euclidean metric, and $\omega_n=|\B^n|$ for its volume. We denote by $B_c(R)$ the geodesic ball centered at $c$ with radius $R$, with respect to the ambient metric.

For a bounded simply connected planar domain $D$ with smooth boundary, Weinstock \cite{Weinstock1954} proved
\begin{equation*}
    \sigma_1(D)|\partial D|\leq2\pi,
\end{equation*}
with equality precisely for Euclidean disks. By uniformization, the same bound holds for every smooth Riemannian metric on a disk. For higher indices, Hersch, Payne, and Schiffer \cite{HerschPayneSchiffer1974} established $\bs_k(\B^2,h)\leq2\pi k$ for every smooth metric $h$, and Girouard and Polterovich \cite[Theorem~1.3.1]{GirouardPolterovich2010} proved sharpness through degeneration to $k$ identical Euclidean disks. These results give
\begin{equation}\label{eq:disk-supremum}
    \bs_k^*(\B^2,[\geuc])=2\pi k,\qquad k\geq1.
\end{equation}
At $k=1$, the Euclidean metric attains the supremum. Smooth attainment is impossible for $k\geq2$, as proved by Girouard and Polterovich \cite[Theorem~1.3.6]{GirouardPolterovich2010} at $k=2$ and by Fraser and Schoen \cite[Theorem~2.3]{FraserSchoen2020} at higher indices. The latter proof uses their rigidity theorem \cite[Theorem~2.1]{FraserSchoen2015}: every proper branched minimal immersion of a disk into a Euclidean unit ball, meeting the boundary sphere orthogonally, has an equatorial plane disk as its image. On the annulus, Fraser and Schoen \cite[Theorem~1.3]{FraserSchoen2016} determined the sharp bound for the first normalized Steklov eigenvalue and characterized the maximizing metrics in terms of the critical catenoid.

On a compact connected surface with boundary, Petrides \cite{Petrides2019} established
\begin{equation*}
    \bs_k^*(\Omega,[g])\geq\bs_{k-1}^*(\Omega,[g])+2\pi,\qquad \bs_k^*(\Omega,[g])\geq2\pi k,\qquad k\geq1;
\end{equation*}
see also \cite[Theorem~1.3]{Medvedev2022}. Strict inequality in the first estimate ensures the existence of a smooth maximizing metric in the conformal class. Studying degeneration of conformal classes, Medvedev \cite[Theorems~1.4 and~1.5]{Medvedev2022} proved that on every fixed compact connected surface with boundary,
\begin{equation}\label{eq:surface-infimum}
    \inf_{[g]}\bs_k^*(\Omega,[g])=2\pi k,\qquad k\geq1.
\end{equation}

In dimensions $n\geq3$, the volume factor in \eqref{eq:conformal-spectrum} is essential. Colbois, El Soufi, and Girouard \cite[Theorem~1.1]{ColboisElSoufiGirouard2019} showed that $\sigma_1$ can be made arbitrarily large within a fixed conformal class while the induced boundary metric remains unchanged. Thus normalization by boundary area alone gives an infinite conformal supremum. Jammes \cite[Theorem~1.2]{Jammes2014} also showed that any finite initial list of positive, unnormalized Steklov eigenvalues can be prescribed within a fixed conformal class in these dimensions.

For the mixed normalization, Colbois, El Soufi, and Girouard \cite{ColboisElSoufiGirouard2011} proved that on smooth bounded domains in complete manifolds conformally equivalent to complete manifolds with nonnegative Ricci curvature,
\begin{equation*}
    \bs_k(\Omega,h)\leq C_n k^{2/n},\qquad k\geq1,
\end{equation*}
where $C_n$ depends only on $n$. Their proof uses the annulus decomposition of Grigor'yan, Netrusov, and Yau \cite{GrigoryanNetrusovYau2004} to construct disjointly supported test functions with controlled Rayleigh quotients. Hassannezhad \cite[Theorem~4.1]{Hassannezhad2011} obtained the general conformal estimate
\begin{equation}\label{eq:conformal-upper}
    \bs_k^*(\Omega,[g])\leq C(\Omega,[g])k^{2/n},\qquad k\geq1.
\end{equation}
Karpukhin and M\'etras \cite[Section~2.3.1]{KarpukhinMetras2022} observed that this estimate extends to positive boundary densities:
\begin{equation}\label{eq:weighted-conformal-upper}
    \bs_k(\Omega,h,\rho)\leq C(\Omega,[g])k^{2/n},\qquad k\geq1,
\end{equation}
uniformly over $h\in[g]$ and positive $\rho\in C^\infty(\partial\Omega)$; see also \cite[p.~90]{ColboisGirouardGordonSher2024}.

For the first positive Laplace eigenvalue on a closed orientable surface $M$ of genus $\gamma$, Yang and Yau \cite{YangYau1980} proved the bound $\lambda_1(M,h)|M|_h\leq8\pi(\gamma+1)$. Li and Yau \cite{LiYau1982} introduced conformal volume and bounded the area-normalized first Laplace eigenvalue of a compact surface in terms of this invariant. Fraser and Schoen \cite[Definition~5.6]{FraserSchoen2011} introduced the relative $m$-conformal volume
\begin{equation*}
    V_{\mathrm{rc}}(\Omega,m)=\inf_{\varphi}\sup_{\gamma}|\gamma(\varphi(\Omega))|,
\end{equation*}
where $\varphi:(\Omega,g)\to\B^m$ ranges over nondegenerate conformal maps satisfying $\varphi(\partial\Omega)\subset\partial\B^m$, $\gamma$ ranges over conformal diffeomorphisms of $\B^m$, and the $n$-dimensional Euclidean volume is counted with multiplicity. They proved \cite[Theorem~6.2]{FraserSchoen2011} that
\begin{equation}\label{eq:relative-conformal-upper}
    \bs_1(\Omega,g) \leq nV_{\mathrm{rc}}(\Omega,m)^{2/n}
\end{equation}
for every $m$ for which $V_{\mathrm{rc}}(\Omega,m)$ is defined. Cruz, Pessoa, and V\'eras \cite[Theorem~4.2]{CruzPessoaVeras2026} extended the Fraser--Schoen estimate to higher Steklov eigenvalues. If $(\Omega,g)$ admits a proper conformal immersion into $\B^m$, they proved
\begin{equation*}
    \bs_k(\Omega,g) \leq C(n,m)V_{\mathrm{rc}}(\Omega,m)^{2/n}k^{2/n},\qquad k\geq1.
\end{equation*}
where $C(n,m)>0$ depends only on $n$ and $m$.

For $n\geq3$, Bucur, Ferone, Nitsch, and Trombetti \cite[Remark~5]{BucurFeroneNitschTrombetti2021} proved that $n\omega_n^{2/n}$ is the sharp upper bound for the first Steklov eigenvalue with the mixed normalization on bounded convex Euclidean domains. On general Euclidean domains, Vinokurov \cite{Vinokurov2026} obtained upper bounds for the first two positive eigenvalues, with sharp constants for $n\geq7$. Chen, Liu, and Yang \cite{ChenLiuYang2026} determined the sharp constant for the first eigenvalue when $3\leq n\leq6$.
For further Weinstock-type inequalities with prescribed boundary area, see \cite{KwongWei2023} for star-shaped mean convex Euclidean domains, \cite{GuLiWan2025,GuLiWan2026} for their hyperbolic counterparts, and \cite{GaoWeiZhou2026} for outward-minimizing domains in both spaces.

The conformal Laplace spectrum on closed manifolds provides a model for quantitative lower bounds. For a closed connected Riemannian $n$-manifold $(M,g)$, let $\Lambda_k(M,[g])$ be the supremum of $\lambda_k(M,h)|M|_h^{2/n}$ over $h\in[g]$, with the Laplace eigenvalues indexed from zero. Colbois and El Soufi \cite[Theorem~B and Corollary~1]{ColboisElSoufi2003} proved
\begin{equation*}
    \begin{aligned}
        \Lambda_k(M,[g])^{n/2}&\geq\Lambda_{k-1}(M,[g])^{n/2}+n^{n/2}|\mathbb S^n|,\\
        \Lambda_k(M,[g])&\geq n|\mathbb S^n|^{2/n}k^{2/n},\qquad k\geq1,
    \end{aligned}
\end{equation*}
where $|\mathbb S^n|$ is the volume of the unit round sphere. The lower bound at $k=1$ is due to Friedlander and Nadirashvili \cite{FriedlanderNadirashvili1999}.
On closed manifolds of dimension $n\geq3$, Humbert, Petrides, and Premoselli \cite[Theorem~1.3]{HumbertPetridesPremoselli2026} proved that the infima of the positive conformal Laplacian eigenvalues over unit-volume metrics in a fixed conformal class have a finite, positive $\liminf$ after division by $k^{2/n}$.

In dimensions $n\geq3$, Fraser and Schoen \cite[Theorem~1.2]{FraserSchoen2019} proved that every compact connected Riemannian manifold with nonempty smooth boundary admits smooth subdomains with connected boundary whose volumes, boundary areas, and first positive Steklov eigenvalues converge to those of the original manifold. For $n\geq2$, they also constructed boundary gluings whose Steklov eigenvalues converge at every fixed index to those of the disjoint union, with convergence of the boundary areas \cite[Theorem~1.1]{FraserSchoen2020}. For degeneration within a prescribed conformal class, \cref{sec:geometry} establishes a spectral limit with an added Euclidean ball, together with convergence of the volume and boundary mass.

\subsection{Quantitative gaps and lower bounds}
Colbois, Girouard, Gordon, and Sher \cite[Open Question~5.56]{ColboisGirouardGordonSher2024} asked the following question.
\begin{quote}
    \textbf{Open Question 5.56} Given a compact manifold $\Omega$ with boundary and a conformal class $[g]$ of Riemannian metrics on $\Omega$, do we have
    \begin{equation*}
        \overline{\sigma}_k^*(\Omega,[g])>\overline{\sigma}_{k-1}^*(\Omega,[g])\,\,\hbox{for all}\,\,k\geq1?
    \end{equation*}
\end{quote}

Our first main result answers Open Question~5.56 affirmatively for compact connected manifolds by establishing a quantitative gap between consecutive $n/2$-powers of the conformal suprema. This increment is determined by the ball value $\bs_1^*(\B^n,[\geuc])=n\omega_n^{2/n}$; see \cref{rem:first-ball}.
\begin{theorem}\label{thm:main}
    Let $(\Omega,g)$ be a compact connected smooth Riemannian manifold of dimension $n\geq2$ with nonempty smooth boundary. For every $k\geq1$,
    \begin{equation}\label{eq:main-gap}
        \bs_k^*(\Omega,[g])^{n/2}\geq\bs_{k-1}^*(\Omega,[g])^{n/2}+n^{n/2}\omega_n.
    \end{equation}
    More generally, for all integers $k\geq\ell\geq0$,
    \begin{equation}\label{eq:iterated}
        \bs_k^*(\Omega,[g])^{n/2}\geq\bs_\ell^*(\Omega,[g])^{n/2}+(k-\ell)n^{n/2}\omega_n.
    \end{equation}
    In particular, $\bs_1^*(\Omega,[g])\geq n\omega_n^{2/n}$, and the full sequence satisfies
    \begin{equation}\label{eq:universal-growth}
        \bs_k^*(\Omega,[g])\geq n\omega_n^{2/n}k^{2/n},\qquad k\geq1.
    \end{equation}
\end{theorem}

The positive increment in \eqref{eq:main-gap} yields the following consequence.
\begin{corollary}\label{cor:strict-growth}
    Open Question~5.56 has an affirmative answer for compact connected manifolds.
\end{corollary}

\Cref{thm:main} extends the surface gap and universal lower bound of Petrides \cite{Petrides2019} to all dimensions. The estimate \eqref{eq:universal-growth} yields an asymptotic lower bound in each conformal class and a lower bound uniform over all conformal classes on a fixed manifold. In dimension two, Medvedev \cite[Theorem~1.5]{Medvedev2022} proved that the infimum over conformal classes equals $2\pi k$, so the latter bound is sharp.
\begin{corollary}\label{cor:asymptotic-growth}
    Under the assumptions of \cref{thm:main}, every conformal class $[g]$ satisfies
    \begin{equation}
        \liminf_{k\to\infty}\frac{\bs_k^*(\Omega,[g])}{k^{2/n}}\geq n\omega_n^{2/n}.
    \end{equation}
    Moreover, on the fixed manifold $\Omega$,
    \begin{equation*}
        \inf_{[g]}\bs_k^*(\Omega,[g])\geq n\omega_n^{2/n}k^{2/n},\qquad k\geq1.
    \end{equation*}
\end{corollary}
Together with \eqref{eq:conformal-upper}, the first estimate shows that the Steklov suprema grow on the order of $k^{2/n}$ in each conformal class.

The comparison between arbitrary indices also gives a strictness criterion for the universal lower bound.
\begin{remark}
    If $\bs_1^*(\Omega,[g])>n\omega_n^{2/n}$, then \eqref{eq:iterated} with $\ell=1$ makes \eqref{eq:universal-growth} strict at every positive index. On surfaces, whether $\bs_1^*(\Omega,[g])>2\pi$ in every conformal class on a nondisk surface is Open Question~5.39 of \cite{ColboisGirouardGordonSher2024}; see also \cite[Conjecture~1.7]{Medvedev2022} and \cite[Conjecture~0.3]{Petrides2025}. Matthiesen and Petrides \cite[Theorem~1]{MatthiesenPetrides2020} proved this for annuli and M\"obius bands, so \eqref{eq:universal-growth} is strict at every positive index in these conformal classes. An affirmative answer in general would give $\bs_k^*(\Omega,[g])>2\pi k$ on every nondisk surface by \eqref{eq:iterated}, so the infimum over conformal classes would be attained only on the disk, as conjectured in \cite[Conjecture~1.6]{Medvedev2022}.
\end{remark}

The growth order also constrains the form of a quantitative gap in higher dimensions.
\begin{remark}
    For $n>2$, \eqref{eq:main-gap} gives
    \begin{equation*}
        \begin{aligned}
            \bs_k^*(\Omega,[g])-\bs_{k-1}^*(\Omega,[g])\geq\bigl(\bs_{k-1}^*(\Omega,[g])^{n/2}+n^{n/2}\omega_n\bigr)^{2/n}-\bs_{k-1}^*(\Omega,[g])>0.
        \end{aligned}
    \end{equation*}
    The uniform increment concerns the powers $\bs_k^*(\Omega,[g])^{n/2}$. A uniform positive lower bound for $\bs_k^*(\Omega,[g])-\bs_{k-1}^*(\Omega,[g])$ would force linear growth, contrary to \eqref{eq:conformal-upper}.
\end{remark}

We next determine the second conformal Steklov eigenvalue of the Euclidean ball and prove nonattainment by smooth metric--density pairs.
\begin{theorem}\label{thm:second-ball}
    Let $n\geq2$. For every smooth metric $h\in[\geuc]$ on $\B^n$ and every positive smooth boundary density $\rho$,
    \begin{equation*}
        \bs_2(\B^n,h,\rho)<\bs_2^*(\B^n,[\geuc])=2^{2/n}n\omega_n^{2/n}.
    \end{equation*}
    The supremum is approached by a sequence of smooth conformal metrics whose spectra converge to that of the disjoint union of two Euclidean unit balls.
\end{theorem}

Since $\sigma_2(\B^n,\geuc)=1$, \eqref{eq:conformal-spectrum} and \cref{thm:second-ball} yield the following comparison, showing that the Euclidean metric does not maximize the second normalized Steklov eigenvalue in its conformal class.
\begin{corollary}\label{cor:ball}
    On the Euclidean unit ball,
    \begin{equation*}
        \bs_2^*(\B^n,[\geuc])=2^{2/n}n\omega_n^{2/n}>n\omega_n^{2/n}=\bs_2(\B^n,\geuc).
    \end{equation*}
\end{corollary}
\begin{remark}\label{rem:first-ball}
    The Euclidean metric attains the conformal supremum at the first index, complementing the strict comparison at the second index in \cref{cor:ball}. Indeed, the identity map and \cite[Remark~5.8]{FraserSchoen2011} give $V_{\mathrm{rc}}(\B^n,n)=\omega_n$. By conformal invariance, \eqref{eq:relative-conformal-upper} yields $\bs_1(\B^n,h)\leq n\omega_n^{2/n}$ for every $h\in[\geuc]$. The Euclidean metric attains this bound, since $\sigma_1(\B^n,\geuc)=1$, $|\partial\B^n|_{\geuc}=n\omega_n$, and $|\B^n|_{\geuc}=\omega_n$. Thus
    \begin{equation*}
        \bs_1^*(\B^n,[\geuc])=\bs_1(\B^n,\geuc)=n\omega_n^{2/n}.
    \end{equation*}
\end{remark}
We now discuss the sharpness and equality cases in \cref{thm:main}. The estimate \eqref{eq:iterated} follows by summing \eqref{eq:main-gap} over the indices $\ell+1,\ldots,k$. Since each consecutive difference of the $n/2$-powers is bounded below by $n^{n/2}\omega_n$, equality holds precisely when every intervening gap attains this lower bound. Setting $\ell=0$ and using $\bs_0^*(\Omega,[g])=0$ then yields \eqref{eq:universal-growth} after taking the $2/n$-power. Consequently, equality in \eqref{eq:universal-growth} at index $k$ is equivalent to equality in \eqref{eq:main-gap} at every index $1,\ldots,k$, and hence implies equality in \eqref{eq:universal-growth} at every smaller positive index.

In every dimension $n\geq2$, \cref{thm:second-ball,rem:first-ball} give equality in \eqref{eq:main-gap} and \eqref{eq:universal-growth} in the Euclidean ball conformal class at $k=1,2$, and in \eqref{eq:iterated} for $0\leq\ell<k\leq2$. These conclusions extend to every conformal class admitting a conformal diffeomorphism onto the Euclidean ball. Thus all three bounds are sharp at $k=1,2$ in every dimension. At $k=1$, the supremum is attained by the Euclidean ball metric, as explained in \cref{rem:first-ball}. At $k=2$, it is approached by degeneration to two Euclidean balls and is not attained by any smooth metric in the class; see \cref{thm:second-ball,cor:ball}.

In dimension two, Medvedev's formula \eqref{eq:surface-infimum} shows that all three inequalities are sharp on every fixed surface as the conformal class varies. When $\Omega$ is diffeomorphic to a disk, including any bounded simply connected planar domain with smooth boundary, uniformization gives a conformal diffeomorphism onto the Euclidean disk for every smooth metric on $\Omega$. Hence \eqref{eq:disk-supremum} implies equality in all three bounds in every disk conformal class for every admissible choice of indices. For $k\geq2$, no smooth metric attains the supremum, which is approached by degeneration to $k$ identical Euclidean disks \cite{GirouardPolterovich2010,FraserSchoen2020}. At $k=1$, a smooth metric attains the supremum if and only if, after a constant rescaling, there exists a conformal diffeomorphism onto the Euclidean disk whose boundary restriction is an isometry \cite[Theorem~2.3]{FraserSchoen2020}.

\subsection{Critical metrics and boundary densities}\label{sec:critical-metrics}
We next consider criticality for the normalized Steklov eigenvalues under variations of the metric and the boundary density.

Nadirashvili \cite[Section~3]{Nadirashvili1996} introduced the notion of extremality for normalized Laplace eigenvalues on surfaces under smooth metric variations. For the Steklov problem, Karpukhin and M\'etras \cite[Section~3]{KarpukhinMetras2022} considered criticality for metric--density pairs; see also \cite[Definition~5.50]{ColboisGirouardGordonSher2024}. Conformal criticality restricts the metric variations to a fixed conformal class. These notions are recalled in \cref{def:criticality}. On surfaces, Fraser and Schoen \cite[Proposition~5.2]{FraserSchoen2016} showed that smooth metrics maximizing the first normalized Steklov eigenvalue among all smooth metrics give rise to branched conformal free boundary minimal immersions into Euclidean balls. In dimensions $n\geq3$, Karpukhin and M\'etras \cite[Section~2.2]{KarpukhinMetras2022} related conformally critical metric--density pairs to nondegenerate free boundary $n$-harmonic maps.

Using the extremality criteria of Karpukhin and M\'etras \cite[Theorems~9, 10, and~12]{KarpukhinMetras2022}, Colbois, Girouard, Gordon, and Sher \cite[(5.40)]{ColboisGirouardGordonSher2024} observed that, in dimensions $n\geq3$, criticality of $h$ implies criticality of $(h,1)$ in both the unrestricted and conformal settings, provided that
\begin{equation*}
    \sigma_{k-1}(\Omega,h)<\sigma_k(\Omega,h)\qquad\text{or}\qquad \sigma_k(\Omega,h)<\sigma_{k+1}(\Omega,h).
\end{equation*}
This condition is equivalent to $k$ being an endpoint of the multiplicity block containing $\sigma_k(\Omega,h)$. The following question concerns the remaining case, where $k$ lies in the interior of that block \cite[Open Question~5.55]{ColboisGirouardGordonSher2024}.
\begin{quote}
    \textbf{Open Question 5.55} If $g$ is a $\overline{\sigma}_k$-(conformally) critical metric, is $(g,1)$ necessarily a $\overline{\sigma}_k$-(conformally) critical pair?
\end{quote}
We answer this question affirmatively at every positive index, including the interior of a multiplicity block.
\begin{theorem}\label{thm:critical-equivalence}
    Let $\Omega$ be a compact connected smooth manifold of dimension $n\geq2$ with nonempty smooth boundary, and let $h$ be a smooth Riemannian metric. For every $k\geq1$:
    \begin{enumerate}[label=\textup{(\roman*)},leftmargin=*]
        \item $h$ is a $\bs_k$-critical metric if and only if $(h,1)$ is a $\bs_k$-critical pair;
        \item $h$ is a $\bs_k$-conformally critical metric if and only if $(h,1)$ is a $\bs_k$-conformally critical pair.
    \end{enumerate}
\end{theorem}

For a smooth metric realizing the conformal supremum, strict increase of the suprema forces a gap below its $k$th eigenvalue. Moreover, with boundary density one, the same metric realizes the supremum of the weighted functional.
\begin{corollary}\label{cor:maximizer}
    Suppose that $h_*\in[g]$ is smooth and $\bs_k(\Omega,h_*)=\bs_k^*(\Omega,[g])$ for some $k\geq1$. Then
    \begin{equation}\label{eq:maximizer-gap}
        \sigma_{k-1}(\Omega,h_*)<\sigma_k(\Omega,h_*).
    \end{equation}
    Moreover, $(h_*,1)$ is a global maximizer of $\bs_k(\Omega,h,\rho)$ among all $h\in[g]$ and all positive smooth boundary densities $\rho$.
\end{corollary}
\begin{remark}
    The proof of \cref{cor:maximizer} uses \Cref{cor:strict-growth,cor:weighted-supremum}, independently of \cref{thm:critical-equivalence}. The corollary gives a strict left spectral gap and weighted global maximality, hence conformal criticality, for smooth conformal maximizers. The theorem establishes criticality equivalence without maximality or gap assumptions.
\end{remark}

The paper is organized as follows.
\Cref{sec:preliminaries} presents the variational formulas, compactness estimates, and conformal approximation results.
\Cref{sec:geometry} establishes spectral, volume, and boundary mass convergence for a conformal boundary bubble.
\Cref{sec:proof-main} proves the first-index bound, the quantitative gaps, and the corollary on smooth conformal maximizers, and concludes with the proof of \cref{thm:second-ball}.
\Cref{sec:critical-pairs} proves the equivalence of criticality for metrics and metric--density pairs, including at multiple eigenvalues.

\section{Variational preliminaries and conformal approximation}\label{sec:preliminaries}
In this section, we recall the variational characterization and scaling laws for weighted Steklov eigenvalues, together with trace compactness and boundary cutoff estimates. We then establish a conformal approximation of positive boundary densities and review approximation and convergence results for mixed Steklov--Neumann spectra. All functions in the variational characterizations are real valued, and $C^\infty(\Omega)$ denotes functions smooth up to $\partial\Omega$.

\subsection{Variational characterization and scaling}

For a metric $h$ and a positive boundary density $\rho\in C^\infty(\partial\Omega)$, define the Dirichlet energy and boundary mass forms by
\begin{equation}\label{eq:forms}
    \E_h(u,v)=\int_\Omega\langle\nabla u,\nabla v\rangle_h\dv_h, \qquad m_{h,\rho}(u,v)=\int_{\partial\Omega}\rho uv\ds_h.
\end{equation}
Boundary integrals are interpreted using Sobolev traces. When $\rho=1$, we write $m_h=m_{h,1}$. We abbreviate $\E_h(u)=\E_h(u,u)$ and $m_{h,\rho}(u)=m_{h,\rho}(u,u)$, and write
\begin{equation*}
    \|\rho\|_{L^1(\partial\Omega,h)}=\int_{\partial\Omega}\rho\ds_h.
\end{equation*}
With this notation, the min--max principle takes the form
\begin{equation}\label{eq:minmax}
    \sigma_j(\Omega,h,\rho)=\inf_{\substack{F\subset H^1(\Omega),\ \dim F=j+1\\
                                        m_{h,\rho}|_F>0}}
        \ \max_{0\ne u\in F}\frac{\E_h(u)}{m_{h,\rho}(u)}.
\end{equation}
The condition $m_{h,\rho}|_F>0$ means that the boundary form is positive definite on $F$, so no nonzero element of $F$ has vanishing boundary trace. The characterization on the full space $H^1(\Omega)$ follows from the energy-minimizing property of harmonic extension with prescribed trace. For a disjoint union, the form domain is the direct sum of the component form domains, with one zero eigenvalue for each connected component.

For $f>0$, the Dirichlet energy and the volume and boundary area elements transform as follows:
\begin{equation}\label{eq:conformal-forms}
    \E_{f^2h}(u)=\int_\Omega f^{n-2}|\nabla u|_h^2\dv_h, \qquad \ds_{f^2h}=f^{n-1}\ds_h, \qquad \dv_{f^2h}=f^n\dv_h.
\end{equation}
In particular, $\bs_j(\Omega,h,\rho)$ is invariant under constant rescaling of either the metric $h$ or the boundary density $\rho$.

\subsection{Trace compactness and boundary cutoffs}
We next record the estimates used in the spectral convergence arguments. The following boundary Poincar\'e inequality controls the $H^1$ norm in terms of the Dirichlet energy and the trace on a fixed portion of the boundary.
\begin{lemma}\label{lem:anchored}
    Let $(X,h)$ be compact, connected, and smooth with nonempty boundary, and let $\Gamma\subset\partial X$ be a nonempty relatively open set. There exists $C>0$ such that
    \begin{equation*}
        \|u\|_{L^2(X,h)}^2 \leq C\left(\E_h(u)+\|u\|_{L^2(\Gamma,h)}^2\right) \qquad\text{for all }u\in H^1(X).
    \end{equation*}
\end{lemma}
\begin{proof}
    Suppose, to the contrary, that the stated inequality fails. By homogeneity, there exists a sequence $\{u_i\}\subset H^1(X)$ such that
    \begin{equation*}
        \|u_i\|_{L^2(X,h)}=1, \qquad \E_h(u_i)+\|u_i\|_{L^2(\Gamma,h)}^2 \to 0.
    \end{equation*}
    In particular, $\E_h(u_i)\to0$, so the sequence is bounded in $H^1(X)$. Rellich compactness gives, after passing to a subsequence, a function $u\in H^1(X)$ such that $u_i\rightharpoonup u$ in $H^1(X)$ and $u_i\to u$ strongly in $L^2(X,h)$. The compact trace embedding also gives strong convergence of the traces in $L^2(\partial X,h)$.

    By weak lower semicontinuity of the Dirichlet energy,
    \begin{equation*}
        0 \leq \E_h(u) = \int_X|\nabla u|_h^2\dv_h \leq \liminf_{i\to\infty}\E_h(u_i)=0.
    \end{equation*}
    Hence $\nabla u=0$ almost everywhere on $X$. Since $X$ is connected, $u$ is almost everywhere equal to a constant.

    Strong convergence in $L^2(X,h)$ preserves the normalization, so $\|u\|_{L^2(X,h)}=1$. Strong convergence of the traces and $\|u_i\|_{L^2(\Gamma,h)}\to0$ imply $\|u\|_{L^2(\Gamma,h)}=0$. Since $\Gamma$ is nonempty and relatively open in $\partial X$, it has positive boundary measure. Hence the constant $u$ must vanish, contradicting its normalization.
\end{proof}

The trace compactness used above follows from the bounded trace map into $H^{1/2}(\partial X)$ and the compact embedding $H^{1/2}(\partial X)\hookrightarrow L^2(\partial X)$. We apply this compactness on fixed smooth manifolds and on the full Euclidean ball. We also need the following cutoffs near a boundary point, whose Dirichlet energy tends to zero.
\begin{lemma}\label{lem:capacity}
    Let $q\in\partial X$, where $(X,h)$ is a compact smooth manifold of dimension $n\geq2$. There are smooth functions $0\leq\eta_a\leq1$ which vanish near $q$, equal one outside neighborhoods shrinking to $q$, and satisfy
    \begin{equation*}
        \eta_a u \to u \quad\text{in }H^1(X) \text{ and in }L^2(\partial X)
    \end{equation*}
    for every $u\in C^\infty(X)$.
\end{lemma}
\begin{proof}
    Work in a boundary chart centered at $q$. If $n\geq3$, choose a radial cutoff which is zero for $|x|\leq a$, one for $|x|\geq2a$, and has gradient bounded by $C/a$. Then
    \begin{equation*}
        \int_X|\nabla\eta_a|_h^2\dv_h\leq Ca^{n-2}\to0.
    \end{equation*}
    If $n=2$, use the logarithmic profile
    \begin{equation*}
        \eta_a(x)=
        \begin{cases}
            \ 0,& |x|\leq a^2,\\[2pt]
            \ \dfrac{\log(|x|/a^2)}{|\log a|}, & a^2<|x|<a,\\[6pt]
            \ 1,& |x|\geq a.
        \end{cases}
    \end{equation*}
    Smooth the profile near its two transition radii. The smoothing can be chosen so that
    \begin{equation*}
        \int_X|\nabla\eta_a|_h^2\dv_h\leq\frac{C}{|\log a|}\to0.
    \end{equation*}
    For smooth $u$, the bounds on $u$ and $\nabla u$, together with $\nabla(\eta_a u-u)=(\eta_a-1)\nabla u+u\nabla\eta_a$, imply the $H^1$ convergence. Convergence of the traces follows from continuity of the trace map, or directly from the fact that the boundary measure of the affected neighborhood tends to zero.
\end{proof}

\subsection{Conformal approximation of boundary densities}
We extend Jammes's density approximation \cite[Theorem~3.6]{Jammes2014} to arbitrary fixed positive smooth boundary densities, without requiring $\rho\geq1$. We also establish the interior volume limit needed for the normalization in \eqref{eq:conformal-spectrum}.
\begin{lemma}\label{lem:collar}
    Fix a smooth metric $h$ on $\Omega$ and a positive $\rho\in C^\infty(\partial\Omega)$. There are smooth metrics $h_\delta\in[h]$ such that, as $\delta\to0^+$,
    \begin{equation*}
        \begin{aligned}
            \sigma_j(\Omega,h_\delta)&\to\sigma_j(\Omega,h,\rho) &&\text{for every fixed }j\geq0,\\
            |\partial\Omega|_{h_\delta}&=\|\rho\|_{L^1(\partial\Omega,h)}, &|\Omega|_{h_\delta}&\to |\Omega|_{h}.
        \end{aligned}
    \end{equation*}
    For $n=2$, the spectral equality $\sigma_j(\Omega,h_\delta)=\sigma_j(\Omega,h,\rho)$ holds for every $\delta$.
\end{lemma}
\begin{proof}
    Let $\nu_h$ denote the outward $h$-unit normal to $\partial\Omega$. For sufficiently small $s_0>0$, the map $\Phi(y,s)=\exp_y^h(-s\nu_h(y))$ is a diffeomorphism from $\partial\Omega\times[0,s_0)$ onto a collar neighborhood of $\partial\Omega$. We use $(y,s)$ as collar coordinates, where $y$ is the nearest boundary point and $s$ is the inward normal distance to $\partial\Omega$. 
    
    Let $\zeta\in C^\infty([0,\infty))$ satisfy $0\leq\zeta\leq1$, $\zeta=1$ near zero, and $\zeta=0$ on $[1,\infty)$. For $0<\delta<s_0$, define
    \begin{equation*}
        c_\delta(y,s)=1+\zeta(s/\delta)(\rho(y)^{1/(n-1)}-1), \qquad h_\delta=c_\delta^2h,
    \end{equation*}
    and put $c_\delta=1$ outside the collar. The factors $c_\delta$ are smooth and uniformly bounded above and below by positive constants. On $\partial\Omega$, $c_\delta^{n-1}=\rho$. Thus the boundary form of $h_\delta$ is exactly $m_{h,\rho}$, and $|\partial\Omega|_{h_\delta}=\|\rho\|_{L^1(\partial\Omega,h)}$. Since $c_\delta=1$ outside a set whose $h$-volume tends to zero, dominated convergence gives $|\Omega|_{h_\delta}\to |\Omega|_{h}$.

    By \eqref{eq:conformal-forms}, the energy form is
    \begin{equation*}
        \E_{h_\delta}(u)=\int_\Omega c_\delta^{n-2}|\nabla u|_h^2\dv_h.
    \end{equation*}
    Let $\phi_0,\ldots,\phi_j$ be eigenfunctions corresponding to the first $j+1$ eigenvalues of $(\Omega,h,\rho)$, chosen to be orthonormal with respect to $m_{h,\rho}$, and set $F_j=\Span\{\phi_0,\ldots,\phi_j\}$. The eigenvalue equation and orthonormality give
    \begin{equation*}
        m_{h,\rho}(\phi_p,\phi_q)=\delta_{pq},\qquad \E_h(\phi_p,\phi_q)=\sigma_p(\Omega,h,\rho)\delta_{pq},\qquad 0\leq p,q\leq j.
    \end{equation*}
    Denote by $\mathbf{A}_\delta$ and $\mathbf{A}_0$ the energy matrices on $F_j$ with respect to this basis:
    \begin{equation*}
        \begin{aligned}
            (\mathbf{A}_\delta)_{pq} &= \int_\Omega c_\delta^{n-2}\langle\nabla\phi_p,\nabla\phi_q\rangle_h\dv_h, \\
            (\mathbf{A}_0)_{pq}      &= \E_h(\phi_p,\phi_q)=\sigma_p(\Omega,h,\rho)\delta_{pq}.
        \end{aligned}
    \end{equation*}
    Since $c_\delta=1$ outside the collar of width $\delta$, we have $c_\delta^{n-2}\to1$ almost everywhere in $\Omega$. The common bounds for $c_\delta$ and dominated convergence therefore imply $(\mathbf{A}_\delta)_{pq}\to(\mathbf{A}_0)_{pq}$ for every $p,q$.
    Since $c_\delta^{n-1}=\rho$ on $\partial\Omega$, the boundary mass matrix is independent of $\delta$ and equals the identity:
    \begin{equation*}
        (\mathbf{M}_\delta)_{pq} = \int_{\partial\Omega}\phi_p\phi_q\ds_{h_\delta} = \int_{\partial\Omega}\rho\phi_p\phi_q\ds_h = \delta_{pq}.
    \end{equation*}
    In particular, $F_j$ is an admissible test space in \eqref{eq:minmax} for every $\delta$.

    To obtain a uniform estimate on $F_j$, put $\varepsilon_\delta=(j+1)\max_{0\leq p,q\leq j}|(\mathbf{A}_\delta-\mathbf{A}_0)_{pq}|$, which tends to zero. For $u=\sum_{p=0}^j a_p\phi_p$, the Cauchy--Schwarz inequality yields
    \begin{equation*}
        \begin{aligned}
            |\E_{h_\delta}(u)-\E_h(u)| \leq \max_{0\leq p,q\leq j}|(\mathbf{A}_\delta-\mathbf{A}_0)_{pq}| \left(\sum_{p=0}^j|a_p|\right)^2 \leq \varepsilon_\delta\sum_{p=0}^j a_p^2 = \varepsilon_\delta m_{h,\rho}(u).
        \end{aligned}
    \end{equation*}
    Moreover, $\E_h(u)=\sum_{p=0}^j\sigma_p(\Omega,h,\rho)a_p^2\leq\sigma_j(\Omega,h,\rho)m_{h,\rho}(u)$. Thus \eqref{eq:minmax}, applied with the fixed trial space $F_j$, gives
    \begin{equation*}
        \sigma_j(\Omega,h_\delta) \leq \max_{0\ne u\in F_j}\frac{\E_{h_\delta}(u)}{m_{h,\rho}(u)} \leq \sigma_j(\Omega,h,\rho)+\varepsilon_\delta.
    \end{equation*}
    Letting $\delta\to0^+$, we conclude that
    \begin{equation}\label{eq:collar-upper}
        \limsup_{\delta\to0^+}\sigma_j(\Omega,h_\delta) \leq \sigma_j(\Omega,h,\rho).
    \end{equation}

    To prove the reverse inequality, set $L=\liminf_{\delta\to0^+}\sigma_j(\Omega,h_\delta)$ and choose a sequence $\delta_k\to0^+$ such that $\sigma_j(\Omega,h_{\delta_k})\to L$. The upper bound \eqref{eq:collar-upper} ensures that these eigenvalues are uniformly bounded. Let $u_{k,0},\ldots,u_{k,j}$ be eigenfunctions corresponding to the first $j+1$ eigenvalues of $h_{\delta_k}$. Since the boundary form of $h_{\delta_k}$ is exactly $m_{h,\rho}$, we may choose them so that $m_{h,\rho}(u_{k,i},u_{k,l})=\delta_{il}$.

    Choose $c_*>0$ such that $c_{\delta_k}\geq c_*$ on $\Omega$ for every $k$, and put $\rho_*=\min_{\partial\Omega}\rho>0$. The eigenvalue equation and the normalization imply
    \begin{equation*}
        \begin{aligned}
            \E_h(u_{k,i})
            &\leq c_*^{2-n}\E_{h_{\delta_k}}(u_{k,i})
            =c_*^{2-n}\sigma_i(\Omega,h_{\delta_k})
            \leq C,\\
            \|u_{k,i}\|_{L^2(\partial\Omega,h)}^2
            &\leq\rho_*^{-1}m_{h,\rho}(u_{k,i})
            =\rho_*^{-1}.
        \end{aligned}
    \end{equation*}
    Applying \cref{lem:anchored} with $\Gamma=\partial\Omega$, we obtain a uniform bound for $u_{k,i}$ in $H^1(\Omega,h)$. Weak compactness and compactness of the trace operator give, after passing to a common subsequence, functions $u_0,\ldots,u_j\in H^1(\Omega)$ such that, for every $0\leq i\leq j$,
    \begin{equation*}
        \begin{aligned}
            u_{k,i}&\rightharpoonup u_i
                &&\text{in }H^1(\Omega,h),\\
            u_{k,i}|_{\partial\Omega}&\to u_i|_{\partial\Omega}
                &&\text{in }L^2(\partial\Omega,h).
        \end{aligned}
    \end{equation*}
    Boundedness of $\rho$ and strong convergence of the traces preserve the weighted orthonormality:
    \begin{equation*}
        m_{h,\rho}(u_i,u_l)
        =\lim_{k\to\infty}m_{h,\rho}(u_{k,i},u_{k,l})
        =\delta_{il}.
    \end{equation*}
    Consequently, $u_0,\ldots,u_j$ are linearly independent, and $m_{h,\rho}$ is positive definite on $F=\Span\{u_0,\ldots,u_j\}$.

    Fix any $a=(a_0,\ldots,a_j)\in\R^{j+1}$, and write $v_k=\sum_{i=0}^j a_i u_{k,i}$ and $v=\sum_{i=0}^j a_i u_i$. Then $v_k\rightharpoonup v$ in $H^1(\Omega,h)$. The eigenvalue equation and orthonormality give
    \begin{equation*}
        \E_{h_{\delta_k}}(v_k)
        =\sum_{i=0}^j\sigma_i(\Omega,h_{\delta_k})a_i^2
        \leq\sigma_j(\Omega,h_{\delta_k})\sum_{i=0}^j a_i^2.
    \end{equation*}
    For a fixed collar width $0<b<s_0$, let $K_b$ be the complement of the collar of width $b$. For all sufficiently large $k$, we have $\delta_k<b$, and hence $c_{\delta_k}=1$ on $K_b$. Weak lower semicontinuity on this fixed region therefore yields
    \begin{equation*}
        \begin{aligned}
            \int_{K_b}|\nabla v|_h^2\dv_h &\leq \liminf_{k\to\infty}\int_{K_b}|\nabla v_k|_h^2\dv_h \\
                                          &\leq \liminf_{k\to\infty}\E_{h_{\delta_k}}(v_k) \leq \lim_{k\to\infty}\sigma_j(\Omega,h_{\delta_k})\sum_{i=0}^j a_i^2 = L\sum_{i=0}^j a_i^2.
        \end{aligned}
    \end{equation*}
    As $b\to0^+$, the sets $K_b$ increase to the interior of $\Omega$. By monotone convergence and the orthonormality of the limit functions, we obtain
    \begin{equation*}
        \E_h(v)\leq L\sum_{i=0}^j a_i^2,
        \qquad
        m_{h,\rho}(v)=\sum_{i=0}^j a_i^2.
    \end{equation*}
    Since $a$ was arbitrary, every nonzero function in $F$ has Rayleigh quotient at most $L$. Moreover, $F$ has dimension $j+1$ and is admissible in \eqref{eq:minmax}. Hence
    \begin{equation*}
        \sigma_j(\Omega,h,\rho)
        \leq\max_{0\ne v\in F}\frac{\E_h(v)}{m_{h,\rho}(v)}
        \leq L
        =\liminf_{\delta\to0^+}\sigma_j(\Omega,h_\delta).
    \end{equation*}
    Together with \eqref{eq:collar-upper}, this establishes the spectral convergence.

    When $n=2$, the energy form is exactly $\E_h$ for every $\delta$. Since the boundary form is also fixed, the spectral equality follows directly from \eqref{eq:minmax}.
\end{proof}

As a consequence of the collar approximation, allowing an independent positive boundary density leaves the conformal supremum unchanged.

\begin{corollary}\label{cor:weighted-supremum}
    For every $j\geq0$,
    \begin{equation*}
        \bs_j^*(\Omega,[g])=\sup_{\substack{h\in[g]\\
                                        \rho\in C^\infty(\partial\Omega),\ \rho>0}}
            \bs_j(\Omega,h,\rho).
    \end{equation*}
\end{corollary}
\begin{proof}
    The weighted supremum is at least $\bs_j^*(\Omega,[g])$ because the choice $\rho=1$ is admissible. Conversely, for each fixed pair $(h,\rho)$, \cref{lem:collar} gives
    \begin{equation*}
        \bs_j(\Omega,h_\delta) \to \sigma_j(\Omega,h,\rho)\|\rho\|_{L^1(\partial\Omega,h)}|\Omega|_{h}^{(2-n)/n} =\bs_j(\Omega,h,\rho).
    \end{equation*}
    Each $h_\delta$ belongs to $[g]$, so the limit is at most $\bs_j^*(\Omega,[g])$.
\end{proof}

\begin{remark}
    The convergence in \cref{lem:collar} is taken with $(h,\rho)$ fixed. For a degenerating sequence $\{(h_m,\rho_m)\}$ and prescribed positive tolerances $\varepsilon_m\to0$, apply the lemma separately to each pair. We can choose collar widths $\delta_m\to0^+$ and metrics $\widetilde h_m=c_{m,\delta_m}^2h_m\in[h_m]$ such that
    \begin{equation*}
        \begin{aligned}
            \max_{0\leq j\leq m}\left|\sigma_j(\Omega,\widetilde h_m)-\sigma_j(\Omega,h_m,\rho_m)\right| < \varepsilon_m, \qquad \left|\,|\Omega|_{\widetilde h_m}-|\Omega|_{h_m}\,\right| < \varepsilon_m.
        \end{aligned}
    \end{equation*}
    At each step, only finitely many conditions are imposed, and all hold once $\delta_m$ is sufficiently small. This diagonal choice ensures that, for every fixed $j$,
    \begin{equation*}
        \sigma_j(\Omega,\widetilde h_m)-\sigma_j(\Omega,h_m,\rho_m)\to0,\qquad |\Omega|_{\widetilde h_m}-|\Omega|_{h_m}\to0.
    \end{equation*}
    Thus the approximation preserves every fixed spectral limit and the volume limit. Since the lemma is applied with $m$ fixed, the bounds on $c_{m,\delta}$ may depend on $m$; uniform bounds over the degenerating sequence are unnecessary.
\end{remark}

\subsection{Mixed Steklov--Neumann spectra and approximation}
We recall the mixed Steklov--Neumann problem, followed by Jammes's conformal approximation theorem \cite{Jammes2014} and Medvedev's convergence theorem for shrinking holes \cite{Medvedev2022}. Both results will be used in \cref{prop:first-conformal-lower} to establish the lower bound $\bs_1^*(\Omega,[g])\geq n\omega_n^{2/n}$.

Let $h$ be a smooth metric on $\Omega$, and let $U\subset\Omega$ be a connected subdomain with piecewise smooth boundary. Write
\begin{equation*}
    S=\partial U\cap\partial\Omega,\qquad S_N=\partial U\setminus S,\qquad \partial U=S\cup S_N,
\end{equation*}
and assume that $S$ is nonempty and relatively open in $\partial\Omega$. All boundary decompositions in this subsection are understood up to common edges of zero boundary area. For a positive density $\rho\in C^\infty(\partial\Omega)$, the mixed Steklov--Neumann problem is
\begin{equation*}
    \left\{
    \begin{aligned}
        \ \Delta_hu&=0 &&\text{in }U,\\
        \ \partial_{\nu_U}u&=\sigma\rho u &&\text{on }S,\\
        \ \partial_{\nu_U}u&=0 &&\text{on }S_N,
    \end{aligned}
    \right.
\end{equation*}
where $\nu_U$ is the outward unit normal to $U$ on each smooth boundary piece. Its weak formulation is
\begin{equation*}
    \int_U\langle\nabla u,\nabla v\rangle_h\dv_h=\sigma\int_S\rho uv\ds_h\qquad\text{for every }v\in H^1(U).
\end{equation*}
The eigenvalues form a discrete sequence, counted with multiplicity,
\begin{equation*}
    0=\sigma_0^N(U,S,h,\rho|_S)<\sigma_1^N(U,S,h,\rho|_S)\leq\sigma_2^N(U,S,h,\rho|_S)\leq\cdots.
\end{equation*}
When $\rho=1$, we write $\sigma_j^N(U,S,h)$.

The first approximation keeps the metric fixed on $U$ and realizes its mixed spectrum as a limit of Steklov spectra within the original conformal class.
\begin{theorem}[{\cite[Theorem~3.8]{Jammes2014}}]\label{thm:domain-approximation}
    Let $(\Omega,h)$ be a compact connected smooth Riemannian manifold of dimension $n\geq3$ with nonempty boundary. Let $U$ and $S$ be as above, and fix a positive density $\rho\in C^\infty(\partial\Omega)$. There exists a family of smooth metrics $h_\delta\in[h]$ such that, for every fixed $j\geq0$,
    \begin{equation*}
        \left\{
        \begin{aligned}
            \ h_\delta|_U&=h|_U,\\
            \ |\Omega|_{h_\delta}&\to|U|_h,\\
            \ \sigma_j(\Omega,h_\delta,\rho)&\to\sigma_j^N(U,S,h,\rho|_S)
        \end{aligned}
        \right.
        \qquad\text{as }\delta\to0^+.
    \end{equation*}
    The spectral convergence holds with multiplicities and includes convergence of the finite spectral subspaces corresponding to isolated eigenvalue clusters.
\end{theorem}

For the second approximation, the metric is fixed and small balls are removed, with Neumann conditions imposed on the newly created boundary.
\begin{lemma}[{\cite[Lemma~2.1]{Medvedev2022}}]\label{lem:small-hole-convergence}
    Let $(X,h)$ be a compact connected smooth Riemannian manifold of dimension $n\geq2$ with nonempty boundary. Fix distinct points $p_1,\ldots,p_\ell\in X$, which may lie on $\partial X$. Let $B_{p_i}(a)$ denote the geodesic ball in $X$ centered at $p_i$ with radius $a$. For sufficiently small $a>0$, set
    \begin{equation*}
        X_a=X\setminus\bigcup_{i=1}^{\ell}\overline{B_{p_i}(a)},\qquad S_a=\partial X\setminus\bigcup_{i=1}^{\ell}\overline{B_{p_i}(a)}.
    \end{equation*}
    Consider the mixed problem
    \begin{equation*}
        \left\{
        \begin{aligned}
            \ \Delta_hu&=0 &&\text{in }X_a,\\
            \ \partial_{\nu_a}u&=\sigma u &&\text{on }S_a,\\
            \ \partial_{\nu_a}u&=0 &&\text{on }\partial X_a\setminus S_a,
        \end{aligned}
        \right.
    \end{equation*}
    where $\nu_a$ is the outward unit normal to $X_a$. Then, for every fixed $j\geq0$,
    \begin{equation*}
        \sigma_j^N(X_a,S_a,h)\to\sigma_j(X,h)\qquad\text{as }a\to0^+,
    \end{equation*}
    with eigenvalues counted with multiplicity.
\end{lemma}

\section{A conformal boundary bubble and its spectral limit}\label{sec:geometry}
In this section, we construct a family of conformal metrics that develops a Euclidean unit ball near a boundary point as $\eps\to0^+$. The spectrum converges to the union of the weighted spectra of the original manifold and the ball. This construction will give the gap at indices $k\geq2$ after the volume of the original component is adjusted by constant conformal rescaling. Its local metric convergence near the bubble will also be used in \cref{prop:first-conformal-lower} to prove the first-index bound.
\begin{proposition}\label{prop:bubbling}
    Fix a smooth metric $g$ on $\Omega$, a positive $\rho\in C^\infty(\partial\Omega)$, and a constant $\beta>0$. There exist smooth metrics $h_\eps\in[g]$ and positive smooth boundary densities $\rho_\eps$ such that, as $\eps\to0^+$,
    \begin{equation}\label{eq:bubble-normalization}
        |\Omega|_{h_\eps}\to |\Omega|_{g}+\omega_n, \qquad \|\rho_\eps\|_{L^1(\partial\Omega,h_\eps)}\to \|\rho\|_{L^1(\partial\Omega,g)}+\beta n\omega_n,
    \end{equation}
    and
    \begin{equation}\label{eq:bubble-spectral}
        \sigma_j(\Omega,h_\eps,\rho_\eps) \to \sigma_j\bigl((\Omega,g,\rho)\sqcup(\B^n,\geuc,\beta)\bigr) \qquad\text{for every fixed }j\geq0.
    \end{equation}
    The spectrum on the right-hand side of \eqref{eq:bubble-spectral} includes both zero eigenvalues and all multiplicities.
\end{proposition}
We divide the proof into two parts. In \cref{sec:bubble-construction}, we construct the family and establish the volume and boundary mass limits in \eqref{eq:bubble-normalization}. In \cref{sec:spectral}, we prove the spectral convergence in \eqref{eq:bubble-spectral}.

\subsection{Construction and normalization limits}\label{sec:bubble-construction}
We begin by defining the conformal factor and boundary density. We then introduce M\"obius coordinates and compute the resulting volume and boundary mass limits.

\subsubsection{The conformal factor and boundary density}
Choose $p\in\partial\Omega$ and a smooth boundary chart centered at $p$. After a linear change of coordinates preserving the boundary half-space, we may arrange that the chart contains
\begin{equation*}
    U_{2r}=\{x=(x',x_n)\in\R^n:|x|<2r,\ x_n\geq0\}
\end{equation*}
and that $g_{ij}(0)=\delta_{ij}$. We identify $U_{2r}$ and its subsets with their images in $\Omega$. To simplify notation, we suppress the chart map and its inverse, as well as the corresponding pullbacks of functions and metrics, whenever this causes no ambiguity. In particular,
\begin{equation}\label{eq:local-metric}
    g_{ij}(x)=\delta_{ij}+O(|x|).
\end{equation}
Let $0\leq\chi\leq1$ be a smooth function supported in $U_{2r}$ and equal to one on $U_r$. Put $N=e_n$ and, for $0<\eps<r$, define
\begin{equation*}
    v_\eps(x)=\frac{2\eps}{|x+\eps N|^2}, \qquad t_\eps=\chi v_\eps, \qquad h_\eps=(1+t_\eps)^2g.
\end{equation*}
Extend $t_\eps$ by zero outside the chart. The pole lies outside the boundary half-space, so $1+t_\eps$ is smooth and strictly positive on $\Omega$ for every $\eps>0$. Moreover, as $\eps\to0^+$, $h_\eps\to g$ smoothly on compact subsets of $\Omega\setminus\{p\}$.

On $\partial\Omega$, choose
\begin{equation}\label{eq:bubble-density}
    \rho_\eps =\frac{\rho+\beta t_\eps^{\,n-1}}{(1+t_\eps)^{n-1}}.
\end{equation}
The densities are positive and smooth. Since $(1+t)^{n-1}$ is comparable to $1+t^{n-1}$ for $t\geq0$, they are bounded above and below by positive constants independent of $\eps$. Formula \eqref{eq:bubble-density} gives the exact identity
\begin{equation}\label{eq:mass-splitting}
    \rho_\eps\ds_{h_\eps} =\rho\ds_g+\beta t_\eps^{\,n-1}\ds_g.
\end{equation}
This identity separates the boundary mass into contributions from the original manifold and the bubble.

\subsubsection{M\"obius coordinates}
In the boundary coordinates fixed above, consider the map
\begin{equation}
    T_\eps(x)=N-\frac{2\eps(x+\eps N)}{|x+\eps N|^2}.
\end{equation}
It maps the open half-space $\{x_n>0\}$ diffeomorphically onto $\B^n$ and the boundary plane onto $\partial\B^n\setminus\{N\}$. It is obtained by applying the Euclidean similarity $x\mapsto-x/\eps$, followed by reflection in the sphere centered at $N$ with radius $\sqrt{2}$. Both maps are M\"obius transformations, so their composition $T_\eps$ is also a M\"obius transformation.

Direct calculation gives
\begin{equation}\label{eq:mobius-identities}
    \begin{aligned}
        |T_\eps(x)|^2&=1-\frac{4\eps x_n}{|x+\eps N|^2},\\
        DT_\eps(x)&=-v_\eps(x)\left(\mathbf{I}-2\frac{(x+\eps N)(x+\eps N)^T}{|x+\eps N|^2}\right).
    \end{aligned}
\end{equation}
The matrix in parentheses represents the orthogonal reflection across the hyperplane through the origin perpendicular to $x+\eps N$. Hence
\begin{equation*}
    (DT_\eps)^TDT_\eps=v_\eps^2\mathbf{I},
\end{equation*}
so $T_\eps$ is conformal with conformal factor $v_\eps$. The inverse map and its differential are
\begin{equation}\label{eq:mobius-inverse}
    \begin{aligned}
        x=T_\eps^{-1}(z)&=\eps\left(\frac{2(N-z)}{|N-z|^2}-N\right),\\
        D(T_\eps^{-1})(z)&=\frac{2\eps}{|z-N|^2}\left(-\mathbf{I}+2\frac{(z-N)(z-N)^T}{|z-N|^2}\right).
    \end{aligned}
\end{equation}
We denote the orthogonal matrix in parentheses by $\mathbf{O}(z)$. It is smooth away from $N$ and independent of $\eps$. Formula \eqref{eq:mobius-inverse} also yields
\begin{equation}\label{eq:mobius-radius}
    |x|^2=\eps^2\frac{|z+N|^2}{|z-N|^2}, \qquad \frac1{v_\eps(T_\eps^{-1}(z))}=\frac{2\eps}{|z-N|^2}.
\end{equation}
Thus $D(T_\eps^{-1})(z)=v_\eps(x)^{-1}\mathbf{O}(z)$. On every compact subset of $\overline{\B^n}\setminus\{N\}$, both the inverse map and its conformal factor are $O(\eps)$ with all derivatives in $z$.

\subsubsection{Volume and boundary mass}
We now prove \eqref{eq:bubble-normalization}. In the chosen chart, write $\dv_g=J(x)\dd x$ and $\ds_g=J_\partial(x')\dd x'$. These densities are bounded above and below by positive constants and satisfy $J(0)=J_\partial(0)=1$.

For each integer $1\leq l<n$, the estimate $v_\eps(x)\leq2\eps/(|x|^2+\eps^2)$, polar integration, and the substitution $s=\eps t$ give
\begin{equation*}
    \begin{aligned}
        \int_{U_{2r}}v_\eps^l\dd x \leq C\eps^l\int_0^{2r}\frac{s^{n-1}}{(s^2+\eps^2)^l}\dd s = C\eps^{n-l}\int_0^{2r/\eps}\frac{t^{n-1}}{(1+t^2)^l}\dd t.
    \end{aligned}
\end{equation*}
The integral over $[0,1]$ is uniformly bounded. On $[1,2r/\eps]$, the integrand is bounded by $t^{n-1-2l}$, whose integral gives, for all sufficiently small $\eps$,
\begin{equation}\label{eq:mixed-moments}
    \int_{U_{2r}}v_\eps^l\dd x\leq
    \begin{cases}
        \ C\eps^l,&2l<n,\\
        \ C\eps^l|\log\eps|,&2l=n,\\
        \ C\eps^{n-l},&2l>n,
    \end{cases}
\end{equation}
where $C$ is independent of $\eps$. All three bounds tend to zero as $\eps\to0^+$.

Since $T_\eps$ is conformal with factor $v_\eps$, the change of variables $z=T_\eps(x)$ gives $v_\eps^n\dd x=\dd z$ in the interior and $v_\eps^{n-1}\dd x'=\ds_{\geuc}$ on the boundary plane. Recalling that $t_\eps=\chi v_\eps$, we obtain
\begin{equation*}
    \begin{aligned}
        \int_\Omega t_\eps^n\dv_g&=\int_{\B^n}\chi(T_\eps^{-1}(z))^nJ(T_\eps^{-1}(z))\dd z,\\
        \int_{\partial\Omega}t_\eps^{n-1}\ds_g&=\int_{\partial\B^n}\chi(T_\eps^{-1}(z))^{n-1}J_\partial((T_\eps^{-1}(z))')\ds_{\geuc}.
    \end{aligned}
\end{equation*}
Here $(T_\eps^{-1}(z))'$ denotes the first $n-1$ coordinates of $T_\eps^{-1}(z)$.
Each transformed integrand is understood to vanish outside the image of its coordinate domain. For every fixed $z\in\overline{\B^n}\setminus\{N\}$, we have $T_\eps^{-1}(z)\to0$ as $\eps\to0^+$. Since $\chi=1$ near zero and $J(0)=J_\partial(0)=1$, both integrands tend to one away from $N$. They are uniformly bounded because $\chi$, $J$, and $J_\partial$ are bounded on the coordinate domain. Dominated convergence therefore gives
\begin{equation}\label{eq:top-moments}
    \int_\Omega t_\eps^n\dv_g\to\omega_n, \qquad \int_{\partial\Omega}t_\eps^{n-1}\ds_g\to n\omega_n \qquad\text{as }\eps\to0^+.
\end{equation}

For $1\leq l<n$, the bounds $0\leq\chi\leq1$ and $J\leq C$, together with \eqref{eq:mixed-moments}, give
\begin{equation*}
    0\leq\int_\Omega t_\eps^l\dv_g=\int_{U_{2r}}\chi^lv_\eps^lJ\dd x\leq C\int_{U_{2r}}v_\eps^l\dd x\to0 \qquad\text{as }\eps\to0^+.
\end{equation*}
Since $h_\eps=(1+t_\eps)^2g$, expanding $(1+t_\eps)^n$ now yields
\begin{equation*}
    \begin{aligned}
        |\Omega|_{h_\eps} = |\Omega|_g+\sum_{l=1}^{n-1}\binom nl\int_\Omega t_\eps^l\dv_g+\int_\Omega t_\eps^n\dv_g \to |\Omega|_g+\omega_n \qquad\text{as }\eps\to0^+.
    \end{aligned}
\end{equation*}
Finally, \eqref{eq:mass-splitting} and the boundary limit in \eqref{eq:top-moments} give
\begin{equation*}
    \begin{aligned}
        \int_{\partial\Omega}\rho_\eps\ds_{h_\eps} = \int_{\partial\Omega}\rho\ds_g+\beta\int_{\partial\Omega}t_\eps^{n-1}\ds_g \to \int_{\partial\Omega}\rho\ds_g+\beta n\omega_n \qquad\text{as }\eps\to0^+.
    \end{aligned}
\end{equation*}
This completes the proof of \eqref{eq:bubble-normalization}.

\subsection{Spectral convergence}\label{sec:spectral}
We now prove \eqref{eq:bubble-spectral} for the family constructed in \cref{sec:bubble-construction}.
On $H^1(\Omega)\oplus H^1(\B^n)$, define
\begin{equation*}
    \begin{aligned}
        \E_\oplus((u,w))&=\E_g(u)+\int_{\B^n}|\nabla w|^2\dd z,\\
        m_\oplus((u,w))&=\int_{\partial\Omega}\rho u^2\ds_g+\beta\int_{\partial\B^n}w^2\ds_{\geuc}.
    \end{aligned}
\end{equation*}
The associated eigenvalues are denoted by
\begin{equation*}
    \sigma_j^\oplus=\sigma_j\bigl((\Omega,g,\rho)\sqcup(\B^n,\geuc,\beta)\bigr),
\end{equation*}
enumerated from zero with all multiplicities. 

We first describe the bubble domain and establish uniform extension estimates. These estimates yield compactness and convergence of the boundary mass. We then prove the upper and lower spectral bounds using the min--max principle.

\subsubsection{The bubble domain and uniform extension}
Write $U_r^\circ=U_r\cap\{x_n>0\}$. By \eqref{eq:mobius-radius}, the condition $|x|<r$ is equivalent to $\eps^2|z+N|^2<r^2|z-N|^2$. Completing the square gives
\begin{equation*}
    T_\eps(U_r^\circ)=D_\eps:=\B^n\setminus\overline{B_{c_\eps N}(R_\eps)},
\end{equation*}
where
\begin{equation}\label{eq:cap-parameters}
    c_\eps=\frac{r^2+\eps^2}{r^2-\eps^2}, \qquad R_\eps=\frac{2\eps r}{r^2-\eps^2}, \qquad c_\eps^2=1+R_\eps^2.
\end{equation}
The last identity shows that the two boundary spheres meet orthogonally. The portion of $\partial D_\eps$ corresponding to the original manifold boundary is
\begin{equation*}
    S_\eps=\{z\in\partial\B^n:|z-c_\eps N|>R_\eps\}=T_\eps\bigl(U_r\cap\{x_n=0\}\bigr).
\end{equation*}
Here $U_r\cap\{x_n=0\}$ represents the corresponding portion of the manifold boundary in the chosen coordinates. On $\partial\B^n$, the defining inequality for $S_\eps$ is equivalent to $z_n<1/c_\eps$. Thus the omitted cap shrinks to $N$ as $\eps\to0^+$.

Since $\chi=1$ on $U_r$, we have $h_\eps=(1+v_\eps)^2g$ there. The pullback formula therefore gives the transported metric on $D_\eps$, expressed in coordinate matrices, as
\begin{equation}\label{eq:transported-metric}
    \begin{aligned}
        (T_\eps^{-1})^*h_\eps&=(1+v_\eps(x))^2D(T_\eps^{-1})(z)^Tg(x)D(T_\eps^{-1})(z)\\
        &=\left(1+\frac1{v_\eps(x)}\right)^2\mathbf{O}(z)^Tg(x)\mathbf{O}(z),
    \end{aligned}
\end{equation}
where $x=T_\eps^{-1}(z)$ and $g(x)=(g_{ij}(x))_{i,j=1}^n$ is the coordinate matrix of $g$.

As $\eps\to0^+$, the estimates above, together with \eqref{eq:local-metric} and smoothness of $g$, give $g(x)\to\mathbf{I}$ and $v_\eps(x)^{-1}\to0$ in $C^\infty$ on every compact subset of $\overline{\B^n}\setminus\{N\}$, with derivatives taken with respect to $z$. Since $\mathbf{O}$ is smooth away from $N$ and satisfies $\mathbf{O}^T\mathbf{I}\mathbf{O}=\mathbf{I}$, \eqref{eq:transported-metric} yields smooth convergence of the transported metrics to $\geuc$ on these compact subsets. No conformal flatness assumption on $g$ is required.

To use compactness on the full ball, we extend functions across the omitted cap while uniformly controlling their norms and energies. The following extension estimate applies to any orthogonal cap and is independent of the bubbling parameter.

\begin{lemma}\label{lem:inversion-extension}
    Let $n\geq2$, $c>1$, $R>0$, and $c^2=1+R^2$. Set
    \begin{equation*}
        D=\B^n\setminus\overline{B_{cN}(R)}, \qquad E=\B^n\cap B_{cN}(R).
    \end{equation*}
    There is a linear extension $\X:H^1(D)\to H^1(\B^n)$, equal to the original function on $D$, such that
    \begin{equation*}
        \begin{aligned}
            \|\X w\|_{L^2(\B^n)}^2 \leq 2\|w\|_{L^2(D)}^2,\qquad \int_{\B^n}|\nabla\X w|^2\dd z \leq 2\int_D|\nabla w|^2\dd z.
        \end{aligned}
    \end{equation*}
    The constants are independent of $c$ and $R$.
\end{lemma}

\begin{proof}
    Inversion in the sphere $\partial B_{cN}(R)$ is
    \begin{equation*}
        I(z)=cN+\frac{R^2(z-cN)}{|z-cN|^2}.
    \end{equation*}
    Since $c^2=1+R^2$, $I$ preserves $\B^n$, exchanges $D$ with $E$, and fixes their common interface pointwise. Define
    \begin{equation*}
        \X w(z)=
        \begin{cases}
            \ w(z),&z\in D,\\
            \ w(I(z)),&z\in E.
        \end{cases}
    \end{equation*}
    For fixed $c$ and $R$, the center $cN$ lies outside $\overline{\B^n}$, so inversion is a smooth diffeomorphism on a neighborhood of $\overline{\B^n}$ onto its image. The two pieces have the same trace on the interface, so the Sobolev gluing property for Lipschitz domains gives $\X w\in H^1(\B^n)$.

    For $y\in D$, put $a(y)=R^2/|y-cN|^2\leq1$. The derivative $DI(y)$ is $a(y)$ times an orthogonal matrix, so its absolute Jacobian is $a(y)^n$. Since $I$ is an involution, $DI(I(y))$ has conformal factor $a(y)^{-1}$. Changing variables $z=I(y)$ gives
    \begin{equation*}
        \begin{aligned}
            \int_E|\X w|^2\dd z &=\int_D|w(y)|^2a(y)^n\dd y \leq\int_D|w|^2\dd y,\\
            \int_E|\nabla\X w|^2\dd z &=\int_D|\nabla w(y)|^2a(y)^{n-2}\dd y \leq\int_D|\nabla w|^2\dd y.
        \end{aligned}
    \end{equation*}
    The identities are first obtained for smooth functions and then extended to $H^1(D)$ by density. Adding the integrals over $D$ gives the two extension bounds; the energy estimate uses $n-2\geq0$.
\end{proof}
Combining the preceding extension lemma with \cref{lem:anchored} yields an anchored inequality on $D_\eps$ with a constant independent of $\eps$.
\begin{corollary}\label{cor:uniform-anchored}
    Fix a nonempty relatively open set $\Gamma\subset\partial\B^n$ whose closure avoids $N$. For all sufficiently small $\eps$, $\Gamma\subset S_\eps$ and
    \begin{equation*}
        \|w\|_{H^1(D_\eps)}^2 \leq C_\Gamma\left( \int_{D_\eps}|\nabla w|^2\dd z +\int_\Gamma w^2\ds_{\geuc}\right),
    \end{equation*}
    where $C_\Gamma$ is independent of $\eps$.
\end{corollary}
\begin{proof}
    Let $\X_\eps$ be the extension in \cref{lem:inversion-extension}, with the parameters in \eqref{eq:cap-parameters}. Its trace on $\Gamma$ agrees with that of $w$. Apply \cref{lem:anchored} to $\X_\eps w$ on the full ball and use the extension bounds of \cref{lem:inversion-extension}. Restricting to $D_\eps$ gives the stated estimate.
\end{proof}

\subsubsection{Compactness and convergence of the boundary mass}
We next establish compactness for sequences with bounded energy and boundary mass. The following proposition identifies their limits on the original manifold and on the ball.
\begin{proposition}\label{prop:compactness}
    Let $\eps_i\to0^+$ as $i\to\infty$, and let $u_i\in H^1(\Omega)$ satisfy
    \begin{equation*}
        \E_{h_{\eps_i}}(u_i)+m_{h_{\eps_i},\rho_{\eps_i}}(u_i)\leq C.
    \end{equation*}
    After passing to a subsequence, there are $u\in H^1(\Omega)$ and $w\in H^1(\B^n)$ such that
    \begin{equation*}
        u_i\rightharpoonup u\text{ in }H^1(\Omega,g), \qquad u_i\to u\text{ in }L^2(\partial\Omega,g) \qquad\text{as }i\to\infty.
    \end{equation*}
    With
    \begin{equation*}
        w_i=u_i\circ T_{\eps_i}^{-1}\quad\text{on }D_{\eps_i}, \qquad W_i=\X_{\eps_i}w_i,
    \end{equation*}
    we also have
    \begin{equation*}
        W_i\rightharpoonup w\text{ in }H^1(\B^n), \qquad W_i\to w\text{ in }L^2(\partial\B^n) \qquad\text{as }i\to\infty.
    \end{equation*}
    Moreover,
    \begin{equation*}
        m_{h_{\eps_i},\rho_{\eps_i}}(u_i)\to m_\oplus((u,w)) \qquad\text{as }i\to\infty,
    \end{equation*}
    and
    \begin{equation*}
        \E_\oplus((u,w))\leq\liminf_{i\to\infty}\E_{h_{\eps_i}}(u_i).
    \end{equation*}
    These conclusions hold simultaneously for any fixed finite collection of sequences satisfying the same bound. The corresponding bilinear boundary forms also converge.
\end{proposition}
\begin{proof}
    Since $1+t_\eps\geq1$ and $n\geq2$, \eqref{eq:conformal-forms} gives
    \begin{equation*}
        \E_g(u_i)\leq\E_{h_{\eps_i}}(u_i).
    \end{equation*}
    By \eqref{eq:mass-splitting}, we also have
    \begin{equation*}
        \int_{\partial\Omega}\rho u_i^2\ds_g\leq m_{h_{\eps_i},\rho_{\eps_i}}(u_i).
    \end{equation*}
    Positivity of $\rho$, together with \cref{lem:anchored}, therefore gives a uniform $H^1(\Omega,g)$ bound. Weak compactness and compactness of the trace operator then give the claimed convergence of $u_i$ after passing to a subsequence.

    On $U_r$, we have $\chi=1$ and hence $1+t_{\eps_i}=1+v_{\eps_i}$. Smoothness and positive definiteness of $g$ on $\overline{U_r}$ give $J(x)\sum_{k,l=1}^n g^{kl}(x)\xi_k\xi_l\geq c_0|\xi|^2$ for all $x\in U_r$ and $\xi\in\R^n$, where $(g^{kl})=(g_{kl})^{-1}$ and $c_0>0$ is independent of $i$. Since $n\geq2$, we also have $(1+v_{\eps_i})^{n-2}\geq v_{\eps_i}^{n-2}$. Restricting the energy to $U_r$ therefore yields
    \begin{equation*}
        \begin{aligned}
            \E_{h_{\eps_i}}(u_i) = \int_\Omega (1+t_{\eps_i})^{n-2}|\nabla u_i|_g^2\dv_g &\geq \int_{U_r}(1+v_{\eps_i})^{n-2}|\nabla u_i|_g^2\dv_g \\
                                                                                 &\geq c_0\int_{U_r}v_{\eps_i}^{n-2}|\nabla_x u_i|^2\dd x=c_0\int_{D_{\eps_i}}|\nabla_z w_i|^2\dd z,
        \end{aligned}
    \end{equation*}
    where the last equality uses the conformal change of variables $z=T_{\eps_i}(x)$ in \eqref{eq:mobius-identities}. Fix a nonempty relatively open set $\Gamma\subset\partial\B^n$ whose closure avoids $N$. For all sufficiently large $i$, we have $\Gamma\subset S_{\eps_i}$. The bubble term in \eqref{eq:mass-splitting}, together with the positive lower bound for $J_\partial$, gives
    \begin{equation*}
        \begin{aligned}
            m_{h_{\eps_i},\rho_{\eps_i}}(u_i) = \int_{\partial\Omega}(\rho+\beta t_{\eps_i}^{n-1})u_i^2\ds_g &\geq \beta\int_{\partial\Omega\cap U_r}v_{\eps_i}^{n-1}u_i^2\ds_g \\
                                                                                           &=\beta\int_{S_{\eps_i}}w_i^2J_\partial((T_{\eps_i}^{-1}(z))')\ds_{\geuc}\geq c_1\beta\int_\Gamma w_i^2\ds_{\geuc},
        \end{aligned}
    \end{equation*}
    where $c_1>0$ is independent of $i$. Here, for $z\in S_{\eps_i}$, the inverse image has the form $T_{\eps_i}^{-1}(z)=(x',0)$, and $(T_{\eps_i}^{-1}(z))'=x'$ denotes its first $n-1$ coordinates. Applying \cref{cor:uniform-anchored,lem:inversion-extension}, we obtain
    \begin{equation*}
        \|W_i\|_{H^1(\B^n)}^2\leq2\|w_i\|_{H^1(D_{\eps_i})}^2\leq C\bigl(\E_{h_{\eps_i}}(u_i)+m_{h_{\eps_i},\rho_{\eps_i}}(u_i)\bigr)\leq C.
    \end{equation*}
    Passing to a further subsequence gives the claimed convergence of $W_i$.

    To prove convergence of the boundary mass, first use the strong convergence of the traces of $u_i$ on $\partial\Omega$. The contribution from the original boundary in \eqref{eq:mass-splitting} then satisfies $\int_{\partial\Omega}\rho u_i^2\ds_g\to\int_{\partial\Omega}\rho u^2\ds_g$ as $i\to\infty$. For the bubble term inside $U_r$, the boundary change of variables gives
    \begin{equation}\label{eq:bubble-mass-transform}
        \int_{\partial\Omega\cap U_r}v_{\eps_i}^{n-1}u_i^2\ds_g=\int_{S_{\eps_i}}w_i(z)^2J_\partial((T_{\eps_i}^{-1}(z))')\ds_{\geuc}(z).
    \end{equation}
    Define on $\partial\B^n$
    \begin{equation*}
        K_i(z)=
        \begin{cases}
            \ J_\partial((T_{\eps_i}^{-1}(z))'),&z\in S_{\eps_i},\\
            \ 0,&z\notin S_{\eps_i}.
        \end{cases}
    \end{equation*}
    For every fixed $z\in\partial\B^n\setminus\{N\}$, we have $z\in S_{\eps_i}$ for large $i$ and $T_{\eps_i}^{-1}(z)\to0$ as $i\to\infty$. Thus $K_i\to1$ almost everywhere, and the functions $K_i$ are uniformly bounded. Since $W_i=w_i$ on $S_{\eps_i}$, the right-hand side of \eqref{eq:bubble-mass-transform} equals $\int_{\partial\B^n}K_iW_i^2\ds_{\geuc}$. The strong convergence of $W_i$ in $L^2(\partial\B^n)$ gives, as $i\to\infty$,
    \begin{equation*}
        \left|\int_{\partial\B^n}K_i(W_i^2-w^2)\ds_{\geuc}\right|\leq C\|W_i-w\|_{L^2(\partial\B^n)}\Bigl(\|W_i\|_{L^2(\partial\B^n)}+\|w\|_{L^2(\partial\B^n)}\Bigr)\to0.
    \end{equation*}
    Dominated convergence also gives $\int_{\partial\B^n}K_iw^2\ds_{\geuc}\to\int_{\partial\B^n}w^2\ds_{\geuc}$ as $i\to\infty$.

    On the cutoff region $\partial\Omega\cap(U_{2r}\setminus U_r)$, we have $v_{\eps_i}\leq C\eps_i$. Since $0\leq\chi\leq1$, the remaining bubble mass is bounded by
    \begin{equation*}
        C\eps_i^{n-1}\|u_i\|_{L^2(\partial\Omega,g)}^2\to0 \qquad\text{as }i\to\infty.
    \end{equation*}
    The contributions from these two regions therefore give
    \begin{equation*}
        \beta\int_{\partial\Omega}t_{\eps_i}^{n-1}u_i^2\ds_g\to\beta\int_{\partial\B^n}w^2\ds_{\geuc} \qquad\text{as }i\to\infty.
    \end{equation*}
    Combining this limit with the convergence of the original boundary term in \eqref{eq:mass-splitting} proves the boundary mass convergence.

    To prove the lower bound for the energy, fix small $a,b>0$ and set $K_a=\Omega\setminus U_a$ and $L_b=\B^n\setminus\overline{B_N(b)}$, where $\overline{B_N(b)}=\{z\in\R^n:|z-N|\leq b\}$. By \eqref{eq:mobius-inverse}, for all sufficiently large $i$, we have $L_b\subset D_{\eps_i}$ and $T_{\eps_i}^{-1}(L_b)\subset U_a$. Thus $K_a$ and $T_{\eps_i}^{-1}(L_b)$ are disjoint, and $W_i=u_i\circ T_{\eps_i}^{-1}$ on $L_b$. As $i\to\infty$, $h_{\eps_i}\rightrightarrows g$ on $K_a$ by local uniform convergence on $\Omega\setminus\{p\}$, while $(T_{\eps_i}^{-1})^*h_{\eps_i}\rightrightarrows\geuc$ on $L_b$ by the argument following \eqref{eq:transported-metric}. Restricting the energy to these two regions and changing variables in the second integral therefore gives
    \begin{equation*}
        \begin{aligned}
            \E_{h_{\eps_i}}(u_i)&\geq\int_{K_a}|\nabla u_i|_{h_{\eps_i}}^2\dv_{h_{\eps_i}}+\int_{T_{\eps_i}^{-1}(L_b)}|\nabla u_i|_{h_{\eps_i}}^2\dv_{h_{\eps_i}}\\
            &\geq(1-o(1))\left(\int_{K_a}|\nabla u_i|_g^2\dv_g+\int_{L_b}|\nabla W_i|^2\dd z\right),
        \end{aligned}
    \end{equation*}
    where $o(1)\to0$ as $i\to\infty$ with $a,b$ fixed. Weak lower semicontinuity and the uniform energy bound yield
    \begin{equation*}
        \begin{aligned}
            \int_{K_a}|\nabla u|_g^2\dv_g+\int_{L_b}|\nabla w|^2\dd z&\leq\liminf_{i\to\infty}\left(\int_{K_a}|\nabla u_i|_g^2\dv_g+\int_{L_b}|\nabla W_i|^2\dd z\right)\\
            &\leq\liminf_{i\to\infty}\E_{h_{\eps_i}}(u_i).
        \end{aligned}
    \end{equation*}
    As $a,b\to0^+$, the domains increase to $\Omega\setminus\{p\}$ and $\B^n$, respectively. Since $p$ has zero volume, monotone convergence gives the stated lower bound.

    For a fixed finite collection of sequences, successive extractions give a common subsequence along which all the preceding conclusions hold. Since the coordinate maps and extension operators are linear, the same argument applies to sums and differences. Polarization then yields convergence of the bilinear boundary forms.
\end{proof}

\subsubsection{Recovery spaces and the spectral upper bound}

\begin{lemma}\label{lem:spectral-upper}
    For every $j\geq0$,
    \begin{equation*}
        \limsup_{\eps\to0^+}\sigma_j(\Omega,h_\eps,\rho_\eps)\leq\sigma_j^\oplus.
    \end{equation*}
\end{lemma}
\begin{proof}
    Let $F_j$ be the span of the first $j+1$ eigenfunctions of the direct-sum problem, with an $m_\oplus$-orthonormal basis $U_l=(u_l,w_l)$, $0\leq l\leq j$. Each component is smooth on its manifold. By \cref{lem:capacity}, choose smooth cutoffs $\eta_a$ on $\Omega$ and $\theta_a$ on $\B^n$, taking values in $[0,1]$, which vanish in neighborhoods of $p$ and $N$, respectively, and equal one outside larger neighborhoods shrinking to these points as $a\to0^+$. The cutoff estimates give, for $0\leq l\leq j$,
    \begin{equation*}
        U_l^a=(\eta_a u_l,\theta_a w_l)\to U_l\quad\text{in }H^1(\Omega)\oplus H^1(\B^n) \qquad\text{as }a\to0^+.
    \end{equation*}
    The traces converge strongly as well. Thus the energy and mass matrices on $F_j^a=\Span\{U_0^a,\ldots,U_j^a\}$ converge to those on $F_j$. For sufficiently small $a$, the mass matrix is positive definite, and
    \begin{equation}\label{eq:cutoff-rayleigh}
        \max_{0\ne U\in F_j^a}\frac{\E_\oplus(U)}{m_\oplus(U)}\to\sigma_j^\oplus \qquad\text{as }a\to0^+.
    \end{equation}

    Fix such an $a$. For $U^a=(u^a,w^a)\in F_j^a$, define
    \begin{equation}\label{eq:recovery-map}
        R_{\eps,a}U^a=u^a+\widetilde w_\eps^a, \qquad \widetilde w_\eps^a(x)=
        \begin{cases}
            \ w^a(T_\eps(x)),&x\in U_r,\\
            \ 0,&x\notin U_r.
        \end{cases}
    \end{equation}
    Since $w^a$ vanishes in a fixed neighborhood of $N$, \eqref{eq:mobius-inverse} shows that the support of $\widetilde w_\eps^a$ lies within coordinate distance $C_a\eps$ of $p$, where $C_a>0$ depends on $a$ but not on $\eps$. Since $u^a$ vanishes near $p$, for sufficiently small $\eps$ this support is contained in $U_r$ and disjoint from the support of $u^a$. Consequently, the extension by zero in \eqref{eq:recovery-map} is smooth up to the boundary.

    On the support of $u^a$, the metrics $h_\eps$ converge smoothly to $g$ as $\eps\to0^+$, and the bubble part of the boundary measure tends uniformly to zero. On the support of $w^a$ in ball coordinates, the transported metric in \eqref{eq:transported-metric} converges smoothly to $\geuc$. By \eqref{eq:mass-splitting} and the boundary change of variables, the transported boundary measure on $S_\eps$ is given by
    \begin{equation*}
        (T_\eps^{-1})^*(\rho_\eps\ds_{h_\eps})=\left(\rho(T_\eps^{-1}(z))v_\eps(T_\eps^{-1}(z))^{-(n-1)}+\beta\right)J_\partial((T_\eps^{-1}(z))')\ds_{\geuc}.
    \end{equation*}
    With $a$ fixed, all ball components in $F_j^a$ vanish in a common neighborhood of $N$. The density of the transported boundary measure with respect to $\beta\ds_{\geuc}$ therefore converges uniformly to one on their boundary supports as $\eps\to0^+$. Since the two components have disjoint supports, their cross terms vanish. Hence, for every $U^a=(u^a,w^a)\in F_j^a$,
    \begin{equation*}
        \begin{aligned}
            \E_{h_\eps}(R_{\eps,a}U^a)&=\E_{h_\eps}(u^a)+\E_{h_\eps}(\widetilde w_\eps^a)\\
            &\to \E_g(u^a)+\int_{\B^n}|\nabla w^a|^2\dd z=\E_\oplus(U^a),\\
            m_{h_\eps,\rho_\eps}(R_{\eps,a}U^a)&=m_{h_\eps,\rho_\eps}(u^a)+m_{h_\eps,\rho_\eps}(\widetilde w_\eps^a)\\
            &\to \int_{\partial\Omega}\rho(u^a)^2\ds_g+\beta\int_{\partial\B^n}(w^a)^2\ds_{\geuc}=m_\oplus(U^a),
        \end{aligned}
    \end{equation*}
    as $\eps\to0^+$. Polarization gives convergence of the corresponding bilinear forms. Hence the energy and mass matrices on $R_{\eps,a}F_j^a$, expressed in the transferred basis, converge to those on $F_j^a$. 
    
    Since $F_j^a$ is finite dimensional and its mass matrix is positive definite, for sufficiently small $\eps$ we have
    \begin{equation*}
        m_{h_\eps,\rho_\eps}(R_{\eps,a}U^a)\geq\frac12m_\oplus(U^a)>0 \qquad\text{for every }0\ne U^a\in F_j^a.
    \end{equation*}
    It follows that $R_{\eps,a}$ is injective on $F_j^a$ and that the transferred mass matrix is positive definite. Thus $R_{\eps,a}F_j^a$ has dimension $j+1$ and is admissible in \eqref{eq:minmax}. Applying \eqref{eq:minmax}, we obtain, for sufficiently small $\eps$,
    \begin{equation*}
        \begin{aligned}
            \sigma_j(\Omega,h_\eps,\rho_\eps)&\leq\max_{0\ne v\in R_{\eps,a}F_j^a}\frac{\E_{h_\eps}(v)}{m_{h_\eps,\rho_\eps}(v)} = \max_{0\ne U\in F_j^a}\frac{\E_{h_\eps}(R_{\eps,a}U)}{m_{h_\eps,\rho_\eps}(R_{\eps,a}U)}.
        \end{aligned}
    \end{equation*}
    With $a$ fixed, the matrix convergence gives
    \begin{equation*}
        \begin{aligned}
            \limsup_{\eps\to0^+}\sigma_j(\Omega,h_\eps,\rho_\eps)&\leq\lim_{\eps\to0^+}\max_{0\ne U\in F_j^a}\frac{\E_{h_\eps}(R_{\eps,a}U)}{m_{h_\eps,\rho_\eps}(R_{\eps,a}U)} = \max_{0\ne U\in F_j^a}\frac{\E_\oplus(U)}{m_\oplus(U)}.
        \end{aligned}
    \end{equation*}
    Letting $a\to0^+$ and using \eqref{eq:cutoff-rayleigh} gives the desired spectral upper bound.
\end{proof}

\subsubsection{The spectral lower bound and multiplicities}

\begin{proof}[Completion of the proof of \cref{prop:bubbling}]
    Fix $j\geq0$ and choose a sequence $\eps_i\to0^+$ such that
    \begin{equation*}
        \sigma_j(\Omega,h_{\eps_i},\rho_{\eps_i})\to L:=\liminf_{\eps\to0^+}\sigma_j(\Omega,h_\eps,\rho_\eps) \qquad\text{as }i\to\infty.
    \end{equation*}
    By \cref{lem:spectral-upper}, $L<\infty$. Choose eigenfunctions $u_{i,0},\ldots,u_{i,j}$ for the first $j+1$ eigenvalues, orthonormal with respect to $m_{h_{\eps_i},\rho_{\eps_i}}$. Then, for $0\leq l,q\leq j$,
    \begin{equation}\label{eq:eigenfunction-matrices}
        \begin{aligned}
            m_{h_{\eps_i},\rho_{\eps_i}}(u_{i,l},u_{i,q})=\delta_{lq}, \qquad \E_{h_{\eps_i}}(u_{i,l},u_{i,q})=\sigma_l(\Omega,h_{\eps_i},\rho_{\eps_i})\delta_{lq}.
        \end{aligned}
    \end{equation}
    The uniform energy bounds allow us to apply \cref{prop:compactness} simultaneously to this finite family. Denote the limiting pairs by $U_l=(u_l,w_l)$. Convergence of the bilinear boundary forms gives
    \begin{equation*}
        m_\oplus(U_l,U_q)=\delta_{lq}.
    \end{equation*}
    Thus $U_0,\ldots,U_j$ span a $(j+1)$-dimensional admissible space for the direct-sum min--max problem.

    For any fixed coefficients $a_0,\ldots,a_j\in\R$, we apply the energy lower bound in \cref{prop:compactness} to $\sum_{l=0}^j a_lu_{i,l}$ and use \eqref{eq:eigenfunction-matrices} to obtain
    \begin{equation*}
        \begin{aligned}
            \E_\oplus\left(\sum_{l=0}^j a_lU_l\right)&\leq\liminf_{i\to\infty}\sum_{l=0}^j a_l^2\sigma_l(\Omega,h_{\eps_i},\rho_{\eps_i}) \leq L\sum_{l=0}^j a_l^2=L\,m_\oplus\left(\sum_{l=0}^j a_lU_l\right).
        \end{aligned}
    \end{equation*}
    The min--max principle therefore gives $\sigma_j^\oplus\leq L$. Together with \cref{lem:spectral-upper}, this proves \eqref{eq:bubble-spectral} for every fixed $j\geq0$, with all multiplicities. 
    
    In particular, $\sigma_1(\Omega,h_\eps,\rho_\eps)\to0$ as $\eps\to0^+$, reflecting the second constant mode of the limiting union. Together with \eqref{eq:bubble-normalization}, established in \cref{sec:bubble-construction}, this completes the proof of \cref{prop:bubbling}.
\end{proof}

We now apply the collar approximation to obtain a corresponding construction using metrics alone.
\begin{corollary}\label{cor:unweighted-bubbling}
    For every fixed $(\Omega,g,\rho)$ and $\beta>0$ as in \cref{prop:bubbling}, there is a sequence of smooth metrics $\widehat h_i\in[g]$ such that, as $i\to\infty$,
    \begin{equation*}
        \sigma_j(\Omega,\widehat h_i)\to\sigma_j^\oplus \qquad\text{for every fixed }j\geq0,
    \end{equation*}
    and
    \begin{equation*}
        |\Omega|_{\widehat h_i}\to|\Omega|_g+\omega_n, \qquad |\partial\Omega|_{\widehat h_i}\to\|\rho\|_{L^1(\partial\Omega,g)}+\beta n\omega_n.
    \end{equation*}
\end{corollary}
\begin{proof}
    Choose any sequence $\eps_i\to0^+$ as $i\to\infty$. For each fixed $i\geq1$, apply \cref{lem:collar} to $(h_{\eps_i},\rho_{\eps_i})$. Only finitely many approximation conditions are imposed at each step, so we can choose the collar width such that the resulting metric $\widehat h_i\in[h_{\eps_i}]=[g]$ satisfies
    \begin{equation*}
        \begin{aligned}
            \max_{0\leq l\leq i}\left|\sigma_l(\Omega,\widehat h_i)-\sigma_l(\Omega,h_{\eps_i},\rho_{\eps_i})\right|&<\frac1i,\\
            \left|\,|\Omega|_{\widehat h_i}-|\Omega|_{h_{\eps_i}}\,\right|&<\frac1i.
        \end{aligned}
    \end{equation*}
    The collar construction also gives the exact identity $|\partial\Omega|_{\widehat h_i}=\|\rho_{\eps_i}\|_{L^1(\partial\Omega,h_{\eps_i})}$. For every fixed $j$, the first estimate applies whenever $i\geq j$, and \cref{prop:bubbling} yields
    \begin{equation*}
        \left|\sigma_j(\Omega,\widehat h_i)-\sigma_j^\oplus\right|\leq\frac1i+\left|\sigma_j(\Omega,h_{\eps_i},\rho_{\eps_i})-\sigma_j^\oplus\right|\to0 \qquad\text{as }i\to\infty.
    \end{equation*}
    The remaining limits follow from the volume estimate, the exact boundary area identity, and the limits in \cref{prop:bubbling} as $i\to\infty$.
\end{proof}

\section{Quantitative gaps and their consequences}\label{sec:proof-main}
In this section, we first establish the lower bound at $k=1$. We then prove the gap at higher indices, deduce the comparison between arbitrary indices, and give the proof of \cref{cor:maximizer}. We conclude with the proof of \cref{thm:second-ball}.

We will use the following data for the Euclidean unit ball with density one:
\begin{equation}\label{eq:ball-data}
    \sigma_0(\B^n)=0,\qquad \sigma_1(\B^n)=\cdots=\sigma_n(\B^n)=1, \qquad |\B^n|=\omega_n,\quad |\partial\B^n|=n\omega_n.
\end{equation}
The restrictions of homogeneous harmonic polynomials of degree $l$ are Steklov eigenfunctions with eigenvalue $l$, and completeness of the spherical harmonics gives \eqref{eq:ball-data}.

\subsection{A lower bound for the first conformal eigenvalue}
The first-index bound requires a separate argument. The local metric convergence from \cref{sec:geometry}, together with conformal approximation on a boundary subdomain, allows us to collapse the complement and retain only the ball in the limit.
\begin{proposition}\label{prop:first-conformal-lower}
    Under the assumptions of \cref{thm:main},
    \begin{equation*}
        \bs_1^*(\Omega,[g])\geq n\omega_n^{2/n}.
    \end{equation*}
\end{proposition}
\begin{proof}
    When $n=2$, the assertion follows from Medvedev's formula $\inf_{[g]}\bs_1^*(\Omega,[g])=2\pi$ \cite[Theorem~1.5]{Medvedev2022}. Assume henceforth that $n\geq3$.

    Fix a smooth metric $h\in[g]$ and a connected subdomain $U\subset\Omega$ satisfying the hypotheses of \cref{thm:domain-approximation}, with $S=\partial U\cap\partial\Omega$. Taking $\rho=1$ in that theorem gives smooth metrics $h_\delta\in[h]=[g]$. Since $h_\delta|_U=h|_U$, the induced metric on $S$ is unchanged, and hence
    \begin{equation*}
        |\partial\Omega|_{h_\delta}=\int_S\ds_{h_\delta}+\int_{\partial\Omega\setminus S}\ds_{h_\delta}=|S|_h+|\partial\Omega\setminus S|_{h_\delta}\geq|S|_h.
    \end{equation*}
    The definition of the conformal supremum therefore gives, for every sufficiently small $\delta>0$,
    \begin{equation*}
        \begin{aligned}
            \bs_1^*(\Omega,[g]) \geq \bs_1(\Omega,h_\delta)=\sigma_1(\Omega,h_\delta)|\partial\Omega|_{h_\delta}|\Omega|_{h_\delta}^{(2-n)/n} \geq \sigma_1(\Omega,h_\delta)|S|_h|\Omega|_{h_\delta}^{(2-n)/n}.
        \end{aligned}
    \end{equation*}
    Taking $\delta\to0^+$ and using the spectral and volume limits in \cref{thm:domain-approximation}, we obtain
    \begin{equation}\label{eq:first-domain-comparison}
        \begin{aligned}
            \bs_1^*(\Omega,[g]) \geq \lim_{\delta\to0^+}\left(\sigma_1(\Omega,h_\delta)|S|_h|\Omega|_{h_\delta}^{(2-n)/n}\right) = \sigma_1^N(U,S,h)|S|_h|U|_h^{(2-n)/n}.
        \end{aligned}
    \end{equation}

    Fix $0<b<1$ and set $L_b=\B^n\setminus\overline{B_N(b)}$ and $S_b=\partial\B^n\setminus\overline{B_N(b)}$, where $B_N(b)$ is the Euclidean ball centered at $N$ with radius $b$. In the boundary coordinates of \cref{sec:bubble-construction}, \eqref{eq:mobius-inverse} implies that, for sufficiently small $\eps>0$, we have $U_{\eps,b}=T_\eps^{-1}(L_b)\subset U_r$ and $S_{\eps,b}=T_\eps^{-1}(S_b)=\partial U_{\eps,b}\cap\partial\Omega$.

    With $b$ fixed, the convergence established after \eqref{eq:transported-metric} gives $(T_\eps^{-1})^*h_\eps\to\geuc$ smoothly on $\overline{L_b}$ as $\eps\to0^+$. Thus, for $u\in H^1(U_{\eps,b})$ and $w=u\circ T_\eps^{-1}$, changing variables gives
    \begin{equation*}
        \begin{aligned}
            (1-o(1))\int_{L_b}|\nabla w|^2\dd z&\leq\int_{U_{\eps,b}}|\nabla u|_{h_\eps}^2\dv_{h_\eps}\leq(1+o(1))\int_{L_b}|\nabla w|^2\dd z,\\
            (1-o(1))\int_{S_b}w^2\ds_{\geuc}&\leq\int_{S_{\eps,b}}u^2\ds_{h_\eps}\leq(1+o(1))\int_{S_b}w^2\ds_{\geuc},
        \end{aligned}
    \end{equation*}
    where $o(1)\to0$ as $\eps\to0^+$, uniformly in $u$. The map $u\mapsto w$ is a linear isomorphism between the two $H^1$ spaces and preserves the admissibility and dimensions of trial spaces. Comparing the Rayleigh quotients and applying the min--max principle, with a common nonnegative error $o(1)$, yields
    \begin{equation*}
        \frac{1-o(1)}{1+o(1)}\leq\frac{\sigma_1^N(U_{\eps,b},S_{\eps,b},h_\eps)}{\sigma_1^N(L_b,S_b,\geuc)}\leq\frac{1+o(1)}{1-o(1)}.
    \end{equation*}
    Likewise, the transported measures satisfy $(T_\eps^{-1})^*\dv_{h_\eps}=(1+o(1))\dd z$ on $L_b$ and $(T_\eps^{-1})^*\ds_{h_\eps}=(1+o(1))\ds_{\geuc}$ on $S_b$, with uniform errors. Integrating over these fixed sets and combining the resulting limits with the eigenvalue estimate, we obtain
    \begin{equation*}
        \left\{
        \begin{aligned}
            \ \sigma_1^N(U_{\eps,b},S_{\eps,b},h_\eps)&\to\sigma_1^N(L_b,S_b,\geuc),\\
            \ |U_{\eps,b}|_{h_\eps}&\to|L_b|,\\
            \ |S_{\eps,b}|_{h_\eps}&\to|S_b|
        \end{aligned}
        \right.
        \qquad\text{as }\eps\to0^+\text{ with }b\text{ fixed}.
    \end{equation*}
    Applying \eqref{eq:first-domain-comparison} with $(U,S,h)=(U_{\eps,b},S_{\eps,b},h_\eps)$ and letting $\eps\to0^+$ gives, for every $0<b<1$,
    \begin{equation*}
        \bs_1^*(\Omega,[g])\geq\sigma_1^N(L_b,S_b,\geuc)|S_b||L_b|^{(2-n)/n}.
    \end{equation*}

    On $L_b$, the Steklov and Neumann conditions are imposed on $S_b$ and $\partial B_N(b)\cap\B^n$, respectively. Applying \cref{lem:small-hole-convergence} with $X=\overline{\B^n}$ and with the removed ball centered at $N$ gives $\sigma_1^N(L_b,S_b,\geuc)\to\sigma_1(\B^n,\geuc)=1$ as $b\to0^+$. Since the removed portions have vanishing volume and boundary area, we also have $|L_b|\to\omega_n$ and $|S_b|\to n\omega_n$ as $b\to0^+$. Passing to the limit in the preceding inequality yields
    \begin{equation*}
        \begin{aligned}
            \bs_1^*(\Omega,[g])&\geq\lim_{b\to0^+}\left(\sigma_1^N(L_b,S_b,\geuc)|S_b||L_b|^{(2-n)/n}\right)=n\omega_n^{2/n}.
        \end{aligned}
    \end{equation*}
    The limits are taken successively: first $\delta\to0^+$ with $\eps,b$ fixed, then $\eps\to0^+$ with $b$ fixed, and finally $b\to0^+$.
\end{proof}

\subsection{Proof of \texorpdfstring{\cref{thm:main}}{Theorem 1.1}}
By \cref{prop:first-conformal-lower} and $\bs_0^*(\Omega,[g])=0$, \eqref{eq:main-gap} holds when $k=1$. We next prove the consecutive gap for $k\geq2$, and then sum it to obtain the remaining assertions.

Fix $k\geq2$ and a smooth metric $h\in[g]$. Write
\begin{equation*}
    s=\bs_{k-1}(\Omega,h)=\sigma_{k-1}(\Omega,h)|\partial\Omega|_h|\Omega|_h^{(2-n)/n}>0.
\end{equation*}
We first show that
\begin{equation}\label{eq:fixed-metric-gap}
    \bs_k^*(\Omega,[g])\geq\left(s^{n/2}+n^{n/2}\omega_n\right)^{2/n}.
\end{equation}

Fix $V>0$. By the scaling invariance, the normalized value $s$ is invariant under constant conformal rescaling of $h$. We may therefore assume that $|\Omega|_h=V$. Equip $(\Omega,h)$ with the constant boundary density $\rho=\sigma_{k-1}(\Omega,h)>0$. The corresponding eigenvalue and total boundary mass satisfy
\begin{equation*}
    \sigma_{k-1}(\Omega,h,\rho)=1, \qquad \|\rho\|_{L^1(\partial\Omega,h)}=\rho|\partial\Omega|_h=sV^{(n-2)/n}.
\end{equation*}
We compare this component with the unit ball by considering the disjoint union
\begin{equation*}
    (\Omega,h,\rho)\sqcup(\B^n,\geuc,1).
\end{equation*}
Since $\sigma_{k-1}(\Omega,h,\rho)=1$, the original component contributes at most $k-1$ eigenvalues below $1$ and at least $k$ not exceeding $1$. The ball contributes one zero eigenvalue and $n$ eigenvalues equal to $1$. Thus at most $k$ eigenvalues of the union lie below $1$, while at least $k+n+1$ do not exceed $1$, counted with multiplicity. As the indexing starts at zero,
\begin{equation*}
    1\leq\sigma_k\bigl((\Omega,h,\rho)\sqcup(\B^n,\geuc,1)\bigr)\leq1.
\end{equation*}
Thus the eigenvalue at index $k$ is exactly $1$, regardless of the multiplicity of the background eigenvalue.

Applying \cref{cor:unweighted-bubbling} with background $(h,\rho)$ and $\beta=1$, we obtain a sequence of smooth metrics $\widehat h_i\in[h]=[g]$. Using the eigenvalue count and the boundary mass of the original component, we obtain
\begin{equation*}
    \left\{
    \begin{aligned}
        \ \sigma_k(\Omega,\widehat h_i)&\to\sigma_k\bigl((\Omega,h,\rho)\sqcup(\B^n,\geuc,1)\bigr)=1,\\
        \ |\Omega|_{\widehat h_i}&\to V+\omega_n,\\
        \ |\partial\Omega|_{\widehat h_i}&\to\|\rho\|_{L^1(\partial\Omega,h)}+n\omega_n=sV^{(n-2)/n}+n\omega_n
    \end{aligned}
    \right.
    \qquad\text{as }i\to\infty.
\end{equation*}
Since $\widehat h_i\in[g]$, the definition of the conformal supremum gives $\bs_k(\Omega,\widehat h_i)\leq\bs_k^*(\Omega,[g])$. Passing to the limit yields, for every $V>0$,
\begin{equation}\label{eq:volume-comparison}
    \begin{aligned}
        \bs_k^*(\Omega,[g]) &\geq \lim_{i\to\infty}\bs_k(\Omega,\widehat h_i)\\
                            &= \lim_{i\to\infty}\left(\sigma_k(\Omega,\widehat h_i)|\partial\Omega|_{\widehat h_i}|\Omega|_{\widehat h_i}^{(2-n)/n}\right) = \frac{sV^{(n-2)/n}+n\omega_n}{(V+\omega_n)^{(n-2)/n}}.
    \end{aligned}
\end{equation}

Suppose first that $n>2$, and put
\begin{equation*}
    \theta=\frac{V}{V+\omega_n}\in(0,1).
\end{equation*}
As $V$ ranges over $(0,\infty)$, $\theta$ ranges over $(0,1)$, and the right-hand side of \eqref{eq:volume-comparison} becomes
\begin{equation*}
    s\theta^{(n-2)/n}+n\omega_n^{2/n}(1-\theta)^{(n-2)/n}.
\end{equation*}
The construction and \eqref{eq:volume-comparison} are valid for every $V>0$. We therefore obtain the strongest lower bound by choosing $V$ to maximize this expression. H\"older's inequality gives
\begin{equation*}
    s\theta^{(n-2)/n}+n\omega_n^{2/n}(1-\theta)^{(n-2)/n}\leq\left(s^{n/2}+n^{n/2}\omega_n\right)^{2/n}.
\end{equation*}
Equality is attained when
\begin{equation*}
    \theta=\frac{s^{n/2}}{s^{n/2}+n^{n/2}\omega_n}, \qquad V=\frac{s^{n/2}}{n^{n/2}}.
\end{equation*}
The bound from H\"older's inequality is therefore attained and is the maximum of the right-hand side of \eqref{eq:volume-comparison}. The corresponding value of $V$ is positive. Substituting it into \eqref{eq:volume-comparison} proves \eqref{eq:fixed-metric-gap}.

If $n=2$, the volume exponent vanishes and \eqref{eq:volume-comparison} directly gives
\begin{equation*}
    \bs_k^*(\Omega,[g])\geq s+2\pi,
\end{equation*}
which is again \eqref{eq:fixed-metric-gap}.

Finally, choose a sequence of smooth metrics $h_i\in[g]$ such that $\bs_{k-1}(\Omega,h_i)\to\bs_{k-1}^*(\Omega,[g])$ as $i\to\infty$. The supremum is finite by \eqref{eq:conformal-upper}. Applying \eqref{eq:fixed-metric-gap} to each $h_i$ and passing to the limit as $i\to\infty$ gives
\begin{equation*}
    \bs_k^*(\Omega,[g])^{n/2}\geq\bs_{k-1}^*(\Omega,[g])^{n/2}+n^{n/2}\omega_n.
\end{equation*}
Together with \cref{prop:first-conformal-lower}, this establishes \eqref{eq:main-gap} for all $k\geq1$.

It remains to deduce the comparison between arbitrary indices and the universal lower bound. For $k>\ell\geq0$, summing \eqref{eq:main-gap} over the indices $\ell+1,\ldots,k$ gives \eqref{eq:iterated}. The case $k=\ell$ holds with equality. Setting $\ell=0$ and using $\bs_0^*(\Omega,[g])=0$ yields
\begin{equation*}
    \bs_k^*(\Omega,[g])^{n/2}\geq k n^{n/2}\omega_n,\qquad k\geq1,
\end{equation*}
which gives \eqref{eq:universal-growth} and completes the proof of \cref{thm:main}.

\begin{remark}
    The alignment argument applies to $k\geq2$, since it requires $\sigma_{k-1}(\Omega,h)>0$. At $k=1$, the limiting union has two zero modes, and its eigenvalue at index one vanishes. Therefore, the first-index estimate is supplied separately by \cref{prop:first-conformal-lower}.
\end{remark}

\subsection{Proof of \texorpdfstring{\cref{cor:maximizer}}{Corollary 1.10}}
By \cref{cor:strict-growth}, we have
\begin{equation*}
    \bs_{k-1}(\Omega,h_*)\leq\bs_{k-1}^*(\Omega,[g])<\bs_k^*(\Omega,[g])=\bs_k(\Omega,h_*).
\end{equation*}
Cancelling the common positive factor $|\partial\Omega|_{h_*}|\Omega|_{h_*}^{(2-n)/n}$ gives \eqref{eq:maximizer-gap}. For any admissible pair $(h,\rho)$, \cref{cor:weighted-supremum} yields
\begin{equation*}
    \bs_k(\Omega,h,\rho)\leq\bs_k^*(\Omega,[g])=\bs_k(\Omega,h_*)=\bs_k(\Omega,h_*,1).
\end{equation*}
Thus $(h_*,1)$ maximizes the weighted functional. This completes the proof of \cref{cor:maximizer}.

\subsection{Proof of \texorpdfstring{\cref{thm:second-ball}}{Theorem 1.6}}\label{sec:second-ball}
We determine the second conformal Steklov eigenvalue of the Euclidean ball and prove nonattainment by smooth metric--density pairs. The upper bound adapts the folding constructions of \cite{GirouardNadirashviliPolterovich2009,BucurHenrot2019,FreitasLaugesen2022} and the spherical trial functions of \cite{Kim2022} to the weighted Steklov problem, using conformal centering \cite{Laugesen2021} and the reflection-degree argument of \cite{Petrides2014,FreitasLaugesen2022}. Orthogonality is imposed with respect to the weighted boundary measure, while the energy is estimated in the interior. The matching lower bound follows from the two-ball degeneration in \cref{cor:unweighted-bubbling}.
\begin{proof}
    Choose a first positive Steklov eigenfunction $u_1$ of $(\B^n,h,\rho)$. For $a\in\B^n$, consider the M\"obius translation
    \begin{equation*}
        T_a(z)=\frac{(1+2a\cdot z+|z|^2)a+(1-|a|^2)z}{1+2a\cdot z+|a|^2|z|^2}.
    \end{equation*}
    It is a conformal automorphism of $\B^n$, extending smoothly to its boundary, with $T_a(0)=a$, $T_a^{-1}=T_{-a}$, and $T_0=\Id$.

    Following the cap-folding construction in \cite{GirouardNadirashviliPolterovich2009,BucurHenrot2019,Kim2022} and its hyperbolic formulation in \cite{FreitasLaugesen2022}, for $p\in\partial\B^n$ and $0\leq t<1$, define
    \begin{equation*}
        \begin{aligned}
            H_{p,0} & =\{z\in\B^n:z\cdot p<0\}, & H_{p,t}=T_{tp}(H_{p,0}),\\
            R_{p,t} & =T_{tp}\circ R_{p,0}\circ T_{-tp}, & R_{p,0}(z)=z-2(z\cdot p)p.
        \end{aligned}
    \end{equation*}
    The map $R_{p,t}$ is the hyperbolic reflection across the separating hypersurface of $H_{p,t}$. The associated fold map is
    \begin{equation*}
        F_{p,t}(z)=
        \begin{cases}
            \ z,&z\in\overline{H_{p,t}},\\
            \ R_{p,t}(z),&z\notin\overline{H_{p,t}}.
        \end{cases}
    \end{equation*}
    Its branches agree along their common interface, so $F_{p,t}$ is Lipschitz. Each branch maps its open half conformally onto $H_{p,t}$, and the folds depend continuously on $(p,t,z)$ for $t<1$.

    We first impose orthogonality to the constant mode. The folded boundary measure $(F_{p,t})_*(\rho\ds_h)$ is finite, positive, and nonatomic, since each point has at most two preimages. By \cite[Corollary~5]{Laugesen2021}, there is a unique $c_{p,t}\in\B^n$ such that
    \begin{equation}\label{eq:ball-fold-center}
        \int_{\partial\B^n}T_{-c_{p,t}}\bigl(F_{p,t}(z)\bigr)\rho\ds_h=0.
    \end{equation}
    The same result gives continuous dependence of the center under weak convergence of the measure. In particular, $c_{p,t}$ is continuous in $(p,t)$ for $t<1$. 

    On $\partial\B^n$, the fold differs from the identity only in the cap
    \begin{equation*}
        \left\{z\in\partial\B^n:z\cdot p>\frac{2t}{1+t^2}\right\}.
    \end{equation*}
    As $t\to1^-$, the $\rho\ds_h$-measure of this cap tends to zero uniformly in $p$. Hence the folded measures converge weakly to $\rho\ds_h$. Set $F_{p,1}=\Id$, and let $c_{p,1}$ be the center of $\rho\ds_h$. Since $(F_{p,1})_*(\rho\ds_h)=\rho\ds_h$ for every $p$, uniqueness of the center implies that $c_{p,1}$ is independent of $p$. The continuous dependence of the center then extends $c_{p,t}$ continuously to $t=1$.

    To impose orthogonality to $u_1$, we follow the spherical construction in \cite[Section~2.8]{Kim2022} and consider
    \begin{equation*}
        W(p,t)=\int_{\partial\B^n}u_1(z)T_{-c_{p,t}}\bigl(F_{p,t}(z)\bigr)\rho\ds_h,\qquad (p,t)\in\partial\B^n\times[0,1].
    \end{equation*}
    The continuity of the centers, the preceding cap estimate, and dominated convergence imply that $W$ is continuous on the closed parameter cylinder, with $W(p,1)$ independent of $p$. At $t=0$, the identities $F_{-p,0}=R_{p,0}\circ F_{p,0}$ and $T_{R_{p,0}a}\circ R_{p,0}=R_{p,0}\circ T_a$, together with uniqueness of the center, give
    \begin{equation*}
        c_{-p,0}=R_{p,0}(c_{p,0}),\qquad W(-p,0)=R_{p,0}W(p,0).
    \end{equation*}
    If $W$ were nowhere zero, the maps $p\mapsto W(p,t)/|W(p,t)|$ would form a homotopy of maps from $\partial\B^n$ to itself. At $t=0$, Petrides's reflection-degree lemma \cite[Claim~3]{Petrides2014} gives nonzero degree; see also \cite[Theorem~2.1]{FreitasLaugesen2022} for another proof. At $t=1$, the map is constant and has degree zero, contradicting homotopy invariance of degree. Therefore $W(p,t)=0$ for some $(p,t)\in\partial\B^n\times[0,1]$.

    Fix such a pair and write $\mathcal P=T_{-c_{p,t}}\circ F_{p,t}=(P_1,\ldots,P_n)$. The two orthogonality conditions are
    \begin{equation*}
        \int_{\partial\B^n}P_i\rho\ds_h=\int_{\partial\B^n}u_1P_i\rho\ds_h=0,\qquad i=1,\ldots,n.
    \end{equation*}
    The min--max principle consequently gives
    \begin{equation*}
        \sigma_2(\B^n,h,\rho)\int_{\partial\B^n}P_i^2\rho\ds_h
        \leq\int_{\B^n}|\nabla P_i|_h^2\dv_h,\qquad i=1,\ldots,n.
    \end{equation*}
    Since $|\mathcal P|=1$ on $\partial\B^n$, summing over all coordinates and applying H\"older's inequality yields
    \begin{equation*}
        \begin{aligned}
            \bs_2(\B^n,h,\rho)\leq|\B^n|_h^{(2-n)/n}\int_{\B^n}|d\mathcal P|_h^2\dv_h\leq\left(\int_{\B^n}|d\mathcal P|_h^n\dv_h\right)^{2/n},
        \end{aligned}
    \end{equation*}
    where $|d\mathcal P|_h^2=\sum_{i=1}^n|\nabla P_i|_h^2$.

    Suppose first that $t<1$. The two branches of $\mathcal P$ are $T_{-c_{p,t}}$ on $H_{p,t}$ and $T_{-c_{p,t}}\circ R_{p,t}$ on $\B^n\setminus\overline{H_{p,t}}$. Both are conformal from $h$ to $\geuc$ and map their domains diffeomorphically onto $T_{-c_{p,t}}(H_{p,t})$. Since $h\in[\geuc]$ and the differential of each branch has $n$ equal singular values, we have
    \begin{equation*}
        |d\mathcal P|_h^n\dv_h=|d\mathcal P|_{\geuc}^n\dd z=n^{n/2}|\det D\mathcal P|\dd z.
    \end{equation*}
    The common interface has zero volume. Changing variables on each branch therefore gives
    \begin{equation*}
        \begin{aligned}
            \int_{\B^n}|d\mathcal P|_h^n\dv_h
            &=n^{n/2}\left(\int_{H_{p,t}}|\det D\mathcal P|\dd z+\int_{\B^n\setminus\overline{H_{p,t}}}|\det D\mathcal P|\dd z\right)\\
            &=2n^{n/2}|T_{-c_{p,t}}(H_{p,t})|<2n^{n/2}\omega_n.
        \end{aligned}
    \end{equation*}
    If $t=1$, then $\mathcal P=T_{-c_{p,1}}$ is a conformal automorphism of $\B^n$. The same calculation with a single branch gives
    \begin{equation*}
        \begin{aligned}
            \int_{\B^n}|d\mathcal P|_h^n\dv_h = n^{n/2}\int_{\B^n}|\det D\mathcal P|\dd z = n^{n/2}|\mathcal P(\B^n)| = n^{n/2}\omega_n.
        \end{aligned}
    \end{equation*}
    Combining either case with the preceding Rayleigh quotient estimate yields
    \begin{equation*}
        \bs_2(\B^n,h,\rho)<2^{2/n}n\omega_n^{2/n}.
    \end{equation*}

    For the reverse bound, apply \cref{cor:unweighted-bubbling} to $(\B^n,\geuc,1)$ with $\beta=1$. The limiting union consists of two Euclidean unit balls, so it has two zero eigenvalues and eigenvalue $1$ at index two. The resulting smooth metrics $\widehat h_i\in[\geuc]$ satisfy
    \begin{equation*}
        \left\{
        \begin{aligned}
            \ \sigma_2(\B^n,\widehat h_i)&\to1,\\
            \ |\B^n|_{\widehat h_i}&\to2\omega_n,\\
            \ |\partial\B^n|_{\widehat h_i}&\to2n\omega_n,
        \end{aligned}
        \right.
        \qquad\text{as }i\to\infty.
    \end{equation*}
    Consequently,
    \begin{equation*}
        \bs_2(\B^n,\widehat h_i)\to(2n\omega_n)(2\omega_n)^{(2-n)/n}
        =2^{2/n}n\omega_n^{2/n}\qquad\text{as }i\to\infty.
    \end{equation*}
    This completes the proof of \cref{thm:second-ball}.
\end{proof}

\section{Criticality under metric and density variations}\label{sec:critical-pairs}
Throughout this section, fix an index $k\geq1$. We prove \cref{thm:critical-equivalence}. We first express the one-sided derivatives of the normalized eigenvalue in terms of a bilinear form on the full eigenspace of $\sigma_k(\Omega,h)$. We then use an infinitesimal collar construction to approximate the contribution of a boundary density variation by metric variations on this fixed eigenspace. The approximation includes all normalization terms and applies at every index in a multiplicity block.

\subsection{Criticality and first variations}
\begin{definition}\label{def:criticality}
    Let $F$ be a real-valued functional on smooth metrics or smooth metric--density pairs. A point $x$ is \emph{$F$-critical} if, along every smooth two-sided path $x(t)$ with $x(0)=x$, one has either
    \begin{equation*}
        F(x(t))\leq F(x)+o(|t|) \quad\text{or}\quad F(x(t))\geq F(x)+o(|t|) \qquad\text{as }t\to0.
    \end{equation*}
    The choice of inequality may depend on the path. For \emph{conformal criticality}, the metric component of each admissible path remains in the conformal class of the initial metric. Along paths of metric--density pairs, the densities are smooth and positive.
\end{definition}

For a fixed path along which both one-sided derivatives exist, the condition in \cref{def:criticality} is equivalent to
\begin{equation}\label{eq:criticality-product}
    D_-F(x(t))\big|_{t=0}\,D_+F(x(t))\big|_{t=0}\leq0.
\end{equation}
Indeed, the upper inequality in \cref{def:criticality} is equivalent to $D_+F\leq0\leq D_-F$, and the lower inequality to $D_-F\leq0\leq D_+F$. The next subsection establishes the existence of these derivatives for the Steklov paths considered here.

Fix a metric $h$ and write $$\sigma:=\sigma_k(\Omega,h).$$ 
Let $E_\sigma$ be the full eigenspace for $\sigma$, equipped with the inner product $m_h$. This space is finite dimensional and consists of smooth functions. Given a smooth symmetric covariant two-tensor $H$ on $\Omega$ and a smooth function $\eta$ on $\partial\Omega$, consider a smooth pair path satisfying
\begin{equation*}
    h(0)=h,\qquad \dot h(0)=H,\qquad \rho(0)=1,\qquad \dot\rho(0)=\eta.
\end{equation*}
Let $H^T$ be the tangential restriction of $H$ to $\partial\Omega$. For fixed $u,v$, consider the forms $\E_{h(t)}(u,v)$ and $m_{h(t),\rho(t)}(u,v)$ from \eqref{eq:forms}. Differentiating at $t=0$ gives
\begin{equation}\label{eq:variation-forms}
    \begin{aligned}
        \dot\E_H(u,v)        &= \left.\frac{\mathrm d}{\mathrm dt}\E_{h(t)}(u,v)\right|_{t=0}=\int_\Omega\left(\frac12\tr_hH\,\langle\nabla u,\nabla v\rangle_h-H(\nabla u,\nabla v)\right)\dv_h,\\
        \dot m_{H,\eta}(u,v) &= \left.\frac{\mathrm d}{\mathrm dt}m_{h(t),\rho(t)}(u,v)\right|_{t=0}=\int_{\partial\Omega}\left(\eta+\frac12\tr_{h|_{\partial\Omega}}H^T\right)uv\ds_h.
    \end{aligned}
\end{equation}
Here $\tr_hH=h^{ij}H_{ij}$, and the gradients are taken with respect to $h$. The variations of the interior volume and total boundary mass are
\begin{equation}\label{eq:variation-volumes}
    \begin{aligned}
        \left.\frac{\mathrm d}{\mathrm dt}|\Omega|_{h(t)}\right|_{t=0}&=\frac12\int_\Omega\tr_hH\dv_h,\\
        \left.\frac{\mathrm d}{\mathrm dt}\|\rho(t)\|_{L^1(\partial\Omega,h(t))}\right|_{t=0}&=\int_{\partial\Omega}\left(\eta+\frac12\tr_{h|_{\partial\Omega}}H^T\right)\ds_h.
    \end{aligned}
\end{equation}

The normalization factor along the path is
\begin{equation*}
    N(t)=\|\rho(t)\|_{L^1(\partial\Omega,h(t))}|\Omega|_{h(t)}^{(2-n)/n},\qquad N(0)=|\partial\Omega|_h|\Omega|_h^{(2-n)/n}.
\end{equation*}
Thus $\bs_k(\Omega,h(t),\rho(t))=N(t)\sigma_k(\Omega,h(t),\rho(t))$. On $E_\sigma$, define the symmetric bilinear form
\begin{equation}\label{eq:normalized-variation}
    \begin{aligned}
        Q_{H,\eta}(u,v) &= N(0)\Bigl[\dot\E_H(u,v)-\sigma\dot m_{H,\eta}(u,v)\Bigr]+\sigma N'(0)m_h(u,v) \\
                        &= |\partial\Omega|_h|\Omega|_h^{(2-n)/n}\Bigg[\dot\E_H(u,v)-\sigma\dot m_{H,\eta}(u,v)+\sigma m_h(u,v) \\
                        &\quad\qquad\cdot\Bigg(\frac{1}{|\partial\Omega|_h}\int_{\partial\Omega}\left(\eta+\frac12\tr_{h|_{\partial\Omega}}H^T\right)\ds_h-\frac{n-2}{2n|\Omega|_h}\int_\Omega\tr_hH\dv_h\Bigg)\Bigg].
    \end{aligned}
\end{equation}
The second equality follows from \eqref{eq:variation-volumes}; the term $\sigma N'(0)m_h(u,v)$ accounts for the variation of the normalization. The eigenvalues of $Q_{H,\eta}$ are those of its self-adjoint representative with respect to $m_h$. For a metric path with density fixed at one, the variation form is $Q_{H,0}$.

\subsection{One-sided derivatives at multiple eigenvalues}
The following lemma determines the two one-sided derivatives at index $k$ from the ordered eigenvalues of $Q_{H,\eta}$, allowing any position within a multiplicity block. The proof constructs a differentiable frame for the isolated spectral cluster, reduces the normalized problem to a symmetric matrix, and tracks the ordering of its first-order terms for $t>0$ and $t<0$.
\begin{lemma}\label{lem:cluster-derivatives}
    Let
    \begin{equation*}
        \sigma_a(\Omega,h)=\cdots=\sigma_b(\Omega,h)=\sigma
    \end{equation*}
    be the full multiplicity block containing index $k$, and let $\mu_1\leq\cdots\leq\mu_{b-a+1}$ be the eigenvalues of $Q_{H,\eta}$. Along any smooth pair path through $(h,1)$ with tangent $(H,\eta)$, we have
    \begin{equation*}
        \begin{aligned}
            D_+\bs_k(\Omega,h(t),\rho(t))\big|_{t=0}&=\mu_{k-a+1},\\
            D_-\bs_k(\Omega,h(t),\rho(t))\big|_{t=0}&=\mu_{b-k+1}.
        \end{aligned}
    \end{equation*}
    Consequently, the condition in \cref{def:criticality} along this path is equivalent to
    \begin{equation*}
        \mu_{k-a+1}\mu_{b-k+1}\leq0.
    \end{equation*}
\end{lemma}
\begin{proof}
    Set $\mathfrak q_t=\E_{h(t)}+m_{h(t),\rho(t)}$ and equip the fixed space $H^1(\Omega)$ with the inner product $\mathfrak q_0$ and norm $\|u\|_0=\mathfrak q_0(u,u)^{1/2}$. Since $h(0)=h$ and $\rho(0)=1$,
    \begin{equation*}
        \|u\|_0^2=\|du\|_{L^2(\Omega,h)}^2+\|u\|_{L^2(\partial\Omega,h)}^2.
    \end{equation*}
    By \cref{lem:anchored} with $\Gamma=\partial\Omega$ and the boundedness of the trace map, this norm is equivalent to the usual $H^1$ norm.

    Relative to the fixed measures $\dv_h$ and $\ds_h$, write
    \begin{equation*}
        \begin{aligned}
            \E_{h(t)}(u,v)&=\int_\Omega\langle\nabla u,\nabla v\rangle_{h(t)}\frac{\sqrt{\det h(t)}}{\sqrt{\det h}}\dv_h,\\
            m_{h(t),\rho(t)}(u,v)&=\int_{\partial\Omega}\rho(t)\frac{\sqrt{\det(h(t)|_{\partial\Omega})}}{\sqrt{\det(h|_{\partial\Omega})}}uv\ds_h.
        \end{aligned}
    \end{equation*}
    Here the gradients in the first integral are taken with respect to $h(t)$, and the determinants are computed in fixed interior and boundary coordinates.
    The coefficients depend smoothly on $t$ in the uniform norm. By the Cauchy--Schwarz inequality, the norm of each integral form is bounded by the uniform norm of its coefficient, with the form norm taken relative to $\|\cdot\|_0$. Taylor estimates for the coefficients and their parameter derivatives therefore give smooth dependence of $\E_{h(t)}$ and $m_{h(t),\rho(t)}$ in form norm. In particular, $\|\mathfrak q_t-\mathfrak q_0\|\leq\frac12$ for sufficiently small $|t|$, so
    \begin{equation*}
        \frac12\|u\|_0^2\leq\mathfrak q_t(u,u)\leq\frac32\|u\|_0^2\qquad\text{for every }u\in H^1(\Omega).
    \end{equation*}

    By Riesz representation with respect to $\mathfrak q_0$, define bounded self-adjoint operators $Y_t$ and $Z_t$ by
    \begin{equation*}
        \mathfrak q_0(Y_tu,v)=\mathfrak q_t(u,v),\qquad \mathfrak q_0(Z_tu,v)=m_{h(t),\rho(t)}(u,v).
    \end{equation*}
    The Riesz correspondence is isometric, so both operators depend smoothly on $t$ in operator norm. Moreover, $Y_0=\Id$ and $\|Y_t-\Id\|\leq\frac12$ for small $|t|$, which gives uniform positivity and invertibility of $Y_t$.

    Let $\gamma$ denote the compact trace map into $L^2(\partial\Omega,h)$ and $\gamma^*$ its adjoint for the fixed inner products. Since
    \begin{equation*}
        \begin{aligned}
            \mathfrak q_0(Z_tu,v)=m_{h(t),\rho(t)}(u,v)&=\left\langle\rho(t)\frac{\sqrt{\det(h(t)|_{\partial\Omega})}}{\sqrt{\det(h|_{\partial\Omega})}}\gamma u,\gamma v\right\rangle_{L^2(\partial\Omega,h)}\\
            &=\mathfrak q_0\left(\gamma^*\left(\rho(t)\frac{\sqrt{\det(h(t)|_{\partial\Omega})}}{\sqrt{\det(h|_{\partial\Omega})}}\gamma u\right),v\right),
        \end{aligned}
    \end{equation*}
    we have $Z_tu=\gamma^*\Big(\rho(t)\frac{\sqrt{\det(h(t)|_{\partial\Omega})}}{\sqrt{\det(h|_{\partial\Omega})}}\gamma u\Big)$. Thus $Z_t$ is compact, and positivity of the boundary mass form makes it nonnegative.

    For small $|t|$, the binomial series
    \begin{equation*}
        Y_t^{-1/2}=\sum_{\ell=0}^{\infty}\binom{-1/2}{\ell}(Y_t-\Id)^\ell
    \end{equation*}
    converges in operator norm and gives smooth dependence of the positive inverse square root. Consequently,
    \begin{equation*}
        C_t=Y_t^{-1/2}Z_tY_t^{-1/2}
    \end{equation*}
    is a smooth family of nonnegative compact self-adjoint operators. For $\lambda\ne0$, the substitution $u=Y_t^{-1/2}w$ transforms $C_tw=\lambda w$ into $Z_tu=\lambda Y_tu$, which is equivalent to
    \begin{equation*}
        \E_{h(t)}(u,v)=(\lambda^{-1}-1)m_{h(t),\rho(t)}(u,v)\qquad\text{for every }v\in H^1(\Omega).
    \end{equation*}
    Hence the positive eigenvalues of $C_t$, in nonincreasing order and counted with multiplicity, are $\lambda_j(t)=\bigl(1+\sigma_j(\Omega,h(t),\rho(t))\bigr)^{-1}$. The invertible map $w\mapsto Y_t^{-1/2}w$ identifies the corresponding eigenspaces of $C_t$ and the Steklov problem.

    Choose a positively oriented circle $\mathcal C$ enclosing the isolated eigenvalue $(1+\sigma)^{-1}$ of $C_0$ and no other spectral point. Since $C_t\to C_0$ in operator norm as $t\to0$, the Neumann series keeps $\mathcal C$ in the resolvent set of $C_t$ and gives a uniform resolvent bound there for small $|t|$. The spectral projection onto the enclosed eigenspaces is
    \begin{equation*}
        \Pi_t=\frac{1}{2\pi\mathrm{i}}\int_{\mathcal C}(z\Id-C_t)^{-1}\dd z.
    \end{equation*}
    If $C_tw=\lambda w$, then $(z\Id-C_t)^{-1}w=(z-\lambda)^{-1}w$. The residue theorem gives
    \begin{equation*}
        \Pi_tw=\frac{1}{2\pi\mathrm{i}}\left(\int_{\mathcal C}\frac{\dd z}{z-\lambda}\right)w=
        \begin{cases}
            \ w,&\lambda\text{ lies inside }\mathcal C,\\
            \ 0,&\lambda\text{ lies outside }\mathcal C.
        \end{cases}
    \end{equation*}
    Thus $\Pi_t$ projects onto the sum of the enclosed eigenspaces. Smoothness of $C_t$ and the uniform resolvent bound on $\mathcal C$ allow differentiation under the integral, so $\Pi_t$ is continuously differentiable in operator norm.
    
    The projections preserve the real space. Since $Y_0=\Id$, we have $\operatorname{ran}\Pi_0=E_\sigma$. For small $|t|$, the estimate $\|\Pi_t-\Pi_0\|<1$ makes each projection injective on the range of the other. Thus $\operatorname{rank}\Pi_t=\operatorname{rank}\Pi_0=b-a+1$, and $\Pi_t$ maps $E_\sigma$ isomorphically onto $\operatorname{ran}\Pi_t$.

    The min--max principle for compact self-adjoint operators gives
    \begin{equation*}
        |\lambda_j(t)-\lambda_j(0)|\leq\|C_t-C_0\|.
    \end{equation*}
    Since $\lambda_a(0)=\cdots=\lambda_b(0)=(1+\sigma)^{-1}$, the eigenvalues $\lambda_a(t),\ldots,\lambda_b(t)$ remain inside $\mathcal C$ for sufficiently small $|t|$. Their number, counted with multiplicity, equals $\operatorname{rank}\Pi_t$, so they exhaust the enclosed cluster.

    Choose an $m_h$-orthonormal basis $w_1(0),\ldots,w_{b-a+1}(0)$ of $\operatorname{ran}\Pi_0=E_\sigma$ and set
    \begin{equation*}
        w_i(t)=\Pi_tw_i(0),\qquad u_i(t)=Y_t^{-1/2}w_i(t),\qquad 1\leq i\leq b-a+1.
    \end{equation*}
    The $w_i(t)$ form a continuously differentiable frame for $\operatorname{ran}\Pi_t$. By the eigenspace correspondence, the $u_i(t)$ form a continuously differentiable frame for the Steklov subspace with indices $a,\ldots,b$. At $t=0$, we have $u_i(0)=w_i(0)$, so the initial Steklov frame is $m_h$-orthonormal.

    Let $\mathbf E(t)$ and $\mathbf M(t)$ be the matrices of $\E_{h(t)}$ and $m_{h(t),\rho(t)}$ in the frame $u_i(t)$. We have $\mathbf E(0)=\sigma\mathbf I$ and $\mathbf M(0)=\mathbf I$, so $\mathbf M(t)$ remains positive definite for small $|t|$. The Steklov eigenvalues in the cluster are those of
    \begin{equation*}
        \mathbf M(t)^{-1/2}\mathbf E(t)\mathbf M(t)^{-1/2}=\sigma\mathbf I+\mathbf M(t)^{-1/2}\bigl(\mathbf E(t)-\sigma\mathbf M(t)\bigr)\mathbf M(t)^{-1/2}.
    \end{equation*}
    Since $\mathbf E(0)-\sigma\mathbf M(0)=0$, the derivative at zero is $\mathbf E'(0)-\sigma\mathbf M'(0)$. Differentiating the energy and mass matrices in the frame $u_i(t)$ gives
    \begin{equation*}
        \begin{aligned}
            \bigl(\mathbf E'(0)-\sigma\mathbf M'(0)\bigr)_{ij} &= \dot\E_H(u_i(0),u_j(0))-\sigma\dot m_{H,\eta}(u_i(0),u_j(0)) \\
                                                               &\qquad+ (\E_h-\sigma m_h)(u_i'(0),u_j(0)) + (\E_h-\sigma m_h)(u_i(0),u_j'(0)).
        \end{aligned}
    \end{equation*}
    Since $u_i(0),u_j(0)\in E_\sigma$, the weak eigenvalue equation $\E_h(u,v)=\sigma m_h(u,v)$ for $u\in E_\sigma$ and $v\in H^1(\Omega)$, together with symmetry, implies that the last two terms vanish. Therefore,
    \begin{equation*}
        \bigl(\mathbf E'(0)-\sigma\mathbf M'(0)\bigr)_{ij}=\dot\E_H(u_i(0),u_j(0))-\sigma\dot m_{H,\eta}(u_i(0),u_j(0)).
    \end{equation*}

    Multiplying the resulting first-order expansion by $N(t)=N(0)+tN'(0)+o(|t|)$ gives
    \begin{equation}\label{eq:cluster-expansion}
        \begin{aligned}
            N(t)& \mathbf M(t)^{-1/2}\mathbf E(t)\mathbf M(t)^{-1/2}\\
                &\quad= N(0)\sigma\mathbf I+t\Bigl[N(0)\bigl(\mathbf E'(0)-\sigma\mathbf M'(0)\bigr)+\sigma N'(0)\mathbf I\Bigr]+o(|t|)\\
                &\quad= N(0)\sigma\mathbf I+t\bigl(Q_{H,\eta}(u_i(0),u_j(0))\bigr)_{i,j=1}^{b-a+1}+o(|t|).
        \end{aligned}
    \end{equation}
    The last equality follows from \eqref{eq:normalized-variation} and $m_h(u_i(0),u_j(0))=\delta_{ij}$. All matrix remainders are measured in operator norm as $t\to0$.

    By the finite-dimensional min--max principle, the remainder in \eqref{eq:cluster-expansion} changes each ordered eigenvalue by $o(|t|)$. The terms $t\mu_1,\ldots,t\mu_{b-a+1}$ are in increasing order for $t>0$ and in reverse order for $t<0$. Since index $k$ occupies position $k-a+1$ in the cluster, we obtain
    \begin{equation*}
        \bs_k(\Omega,h(t),\rho(t))=
        \begin{cases}
            \ \bs_k(\Omega,h)+t\mu_{k-a+1}+o(|t|),&t\to0^+,\\
            \ \bs_k(\Omega,h)+t\mu_{b-k+1}+o(|t|),&t\to0^-.
        \end{cases}
    \end{equation*}
    This proves the one-sided derivative formulas. The product condition then follows from \eqref{eq:criticality-product}.
\end{proof}

\subsection{Approximation of boundary density variations}
We next approximate the full first-variation form of a metric--density pair by forms induced by metric variations alone. Throughout this approximation, the eigenspace $E_\sigma$ and the boundary form $m_h$ remain fixed.

The form $m_h$ defines an inner product on $E_\sigma$. Indeed, if $u\in E_\sigma$ satisfies $m_h(u)=0$, the eigenvalue equation gives $\E_h(u)=\sigma m_h(u)=0$. Hence $u$ is constant by connectedness, and its vanishing boundary trace implies $u=0$.

For a symmetric bilinear form $Q$ on $E_\sigma$, set
\begin{equation*}
    \|Q\|_{E_\sigma,m_h}=\sup_{\substack{u,v\in E_\sigma\\m_h(u)=m_h(v)=1}}|Q(u,v)|.
\end{equation*}
This is the operator norm of the self-adjoint representative of $Q$ with respect to $m_h$.
\begin{lemma}\label{lem:infinitesimal-collar}
    Fix $h$, $H$, and $\eta$ as above. There are smooth symmetric tensors $H_\delta$ on $\Omega$ such that
    \begin{equation*}
        \|Q_{H_\delta,0}-Q_{H,\eta}\|_{E_\sigma,m_h} \leq C\delta\to0.
    \end{equation*}
    Each $H_\delta-H$ is a conformal tensor supported in a collar of width $\delta$. If $H=\varphi h$, then $H_\delta$ is also conformal to $h$. In dimension two, the two variation forms are exactly equal.
\end{lemma}

\begin{proof}
        Recall the collar coordinates and cutoff used in \cref{lem:collar}. Let $\nu_h$ be the outward $h$-unit normal to $\partial\Omega$. For sufficiently small $s_0>0$, the normal exponential map
    \begin{equation*}
        \Phi:\partial\Omega\times[0,s_0)\to\Omega,\qquad \Phi(y,s)=\exp_y^h(-s\nu_h(y))
    \end{equation*}
    is a diffeomorphism onto a collar neighborhood of $\partial\Omega$. We use $(y,s)$ as coordinates on this collar, where $y$ is the nearest boundary point and $s$ is the inward normal distance to $\partial\Omega$. Extend $\eta$ along the normal geodesics by $\eta(\Phi(y,s))=\eta(y)$.

    Let $\zeta\in C^\infty([0,\infty))$ satisfy $0\leq\zeta\leq1$, $\zeta=1$ near zero, and $\zeta=0$ on $[1,\infty)$. For $0<\delta<s_0$, define
    \begin{equation}\label{eq:infinitesimal-collar}
        c_\delta(y,s) =\frac{2}{n-1}\zeta(s/\delta)\eta(y), \qquad H_\delta=H+c_\delta h,
    \end{equation}
    with $c_\delta=0$ outside the collar. In particular, $c_\delta\big|_{\partial\Omega}=\frac{2}{n-1}\eta$ for any $\delta$. The function $c_\delta$ may have either sign. It is smooth and uniformly bounded, and its support has $h$-volume $O(\delta)$. On the boundary,
    \begin{equation*}
        \frac12\tr_{h|_{\partial\Omega}} (H_\delta-H)^T =\frac{n-1}{2}c_\delta=\eta.
    \end{equation*}
    Consequently,
    \begin{equation}\label{eq:exact-boundary-match}
        \dot m_{H_\delta,0}=\dot m_{H,\eta}.
    \end{equation}
    This identity holds for all functions in $H^1(\Omega)$. Since $m_{h(t),\rho(t)}(1,1)=\int_{\partial\Omega}\rho(t)\ds_{h(t)}$, taking both arguments equal to one gives
    \begin{equation*}
        \begin{aligned}
            \left.\frac{d}{dt}|\partial\Omega|_{h+tH_\delta}\right|_{t=0}&=\dot m_{H_\delta,0}(1,1)=\dot m_{H,\eta}(1,1)=\left.\frac{d}{dt}\int_{\partial\Omega}\rho(t)\ds_{h(t)}\right|_{t=0}.
        \end{aligned}
    \end{equation*}
    Thus the metric variation $H_\delta$ and the pair variation $(H,\eta)$ induce exactly the same first variation of the total boundary mass for every fixed $\delta$.

    Since $\tr_h(c_\delta h)=nc_\delta$ and $(c_\delta h)(\nabla u,\nabla v) =c_\delta\langle\nabla u,\nabla v\rangle_h$, equations \eqref{eq:variation-forms} and \eqref{eq:variation-volumes} give
    \begin{equation*}
        \begin{aligned}
            \dot\E_{H_\delta}(u,v)-\dot\E_H(u,v) &=\frac{n-2}{2}\int_\Omega c_\delta\langle\nabla u,\nabla v\rangle_h\dv_h,\\
            \int_\Omega \bigl(\tr_hH_\delta-\tr_hH\bigr)\dv_h &=n\int_\Omega c_\delta\dv_h.
        \end{aligned}
    \end{equation*}
    Together with \eqref{eq:normalized-variation} and \eqref{eq:exact-boundary-match}, these identities yield the following difference of the normalized variation forms:
    \begin{equation}\label{eq:variation-difference}
        \begin{aligned}
            &Q_{H_\delta,0}(u,v)-Q_{H,\eta}(u,v)\\
            &\qquad=\frac{n-2}{2}|\partial\Omega|_{h}|\Omega|_h^{(2-n)/n}\bigg( \int_\Omega c_\delta \langle\nabla u,\nabla v\rangle_h\dv_h -\frac{\sigma m_h(u,v)}{|\Omega|_{h}}\int_\Omega c_\delta\dv_h\bigg).
        \end{aligned}
    \end{equation}
    This formula includes the contributions from both the eigenvalue variation and the variation of the normalization.

    Since $E_\sigma$ is finite dimensional and consists of smooth functions, equivalence of norms gives
    \begin{equation*}
        \|u\|_{C^1(\Omega)}\leq C m_h(u)^{1/2}\qquad\text{for every }u\in E_\sigma.
    \end{equation*}
    Thus, for $m_h(u)=m_h(v)=1$, the gradients of $u$ and $v$ are uniformly bounded, and the Cauchy--Schwarz inequality gives $|m_h(u,v)|\leq1$. Moreover, $c_\delta$ is uniformly bounded and supported in a collar whose $h$-volume is bounded by $C\delta$, so
    \begin{equation*}
        \int_\Omega|c_\delta|\dv_h\leq\|c_\delta\|_{L^\infty(\Omega)}|\operatorname{supp}c_\delta|_h\leq C\delta.
    \end{equation*}
    Consequently, the two terms in \eqref{eq:variation-difference} satisfy
    \begin{equation*}
        \begin{aligned}
            \left|\int_\Omega c_\delta\langle\nabla u,\nabla v\rangle_h\dv_h\right| &\leq \|\nabla u\|_{L^\infty(\Omega,h)}\|\nabla v\|_{L^\infty(\Omega,h)}\int_\Omega|c_\delta|\dv_h \leq C\delta, \\
            \left|\frac{\sigma m_h(u,v)}{|\Omega|_h}\int_\Omega c_\delta\dv_h\right|  &\leq \frac{\sigma}{|\Omega|_h}\int_\Omega|c_\delta|\dv_h                                          \leq C\delta.
        \end{aligned}
    \end{equation*}
    The constants are independent of $\delta$ and of the $m_h$-unit vectors $u,v$. Substituting these estimates into \eqref{eq:variation-difference} and taking the supremum gives
    \begin{equation*}
        \begin{aligned}
            \|Q_{H_\delta,0}-Q_{H,\eta}\|_{E_\sigma,m_h}=\sup_{\substack{u,v\in E_\sigma\\ m_h(u)=m_h(v)=1}}|Q_{H_\delta,0}(u,v)-Q_{H,\eta}(u,v)|\leq C\delta\to0\quad\text{as }\delta\to0^+.
        \end{aligned}
    \end{equation*}
    When $n=2$, the factor $n-2$ in \eqref{eq:variation-difference} vanishes, so $Q_{H_\delta,0}=Q_{H,\eta}$ for every $\delta$. Finally, \eqref{eq:infinitesimal-collar} gives $H_\delta-H=c_\delta h$; if $H=\varphi h$, then $H_\delta=(\varphi+c_\delta)h$, proving the assertion about conformal tensors.
\end{proof}

\subsection{Proof of \texorpdfstring{\cref{thm:critical-equivalence}}{Theorem 1.9}}
Suppose first that $h$ is a $\bs_k$-critical metric. Let $(h(t),\rho(t))$ be an arbitrary smooth pair path through $(h,1)$, and set $H=\dot h(0)$ and $\eta=\dot\rho(0)$. Let $a,b$ be the endpoints of the multiplicity block in \cref{lem:cluster-derivatives}. For each sufficiently small $\delta>0$, choose $H_\delta$ as in \cref{lem:infinitesimal-collar}. The metric path
\begin{equation*}
    h_\delta(t)=h+tH_\delta
\end{equation*}
is smooth and positive definite for $|t|$ sufficiently small. Its initial metric is $h$, and its tangent at zero is $H_\delta$.

Denote the ordered eigenvalues of $Q_{H_\delta,0}$ by $\mu_1^\delta\leq\cdots\leq\mu_{b-a+1}^\delta$. Since $h$ is critical, \cref{lem:cluster-derivatives} gives
\begin{equation*}
    \mu_{k-a+1}^\delta\mu_{b-k+1}^\delta\leq0\qquad\text{for every }\delta.
\end{equation*}
Let $\mu_1\leq\cdots\leq\mu_{b-a+1}$ be the ordered eigenvalues of $Q_{H,\eta}$. The finite-dimensional min--max principle gives
\begin{equation*}
    |\mu_l^\delta-\mu_l|\leq\|Q_{H_\delta,0}-Q_{H,\eta}\|_{E_\sigma,m_h}\to0,\qquad 1\leq l\leq b-a+1,
\end{equation*}
as $\delta\to0^+$. Passing to the limit in the product inequality yields
\begin{equation*}
    \mu_{k-a+1}\mu_{b-k+1}\leq0.
\end{equation*}
By \cref{lem:cluster-derivatives}, this is precisely the condition in \cref{def:criticality} for the original pair path. Since that path was arbitrary, $(h,1)$ is a $\bs_k$-critical pair.

Now suppose that $h$ is $\bs_k$-conformally critical and that the original pair path satisfies $h(t)\in[h]$. Its tangent is $H=\varphi h$ for a smooth function $\varphi$. By \cref{lem:infinitesimal-collar}, $H_\delta=(\varphi+c_\delta)h$, and hence
\begin{equation*}
    h_\delta(t)=\bigl(1+t(\varphi+c_\delta)\bigr)h\in[h]
\end{equation*}
for sufficiently small $|t|$. The same argument therefore applies using only admissible conformal metric paths, proving that $(h,1)$ is conformally critical.

Conversely, if $(h,1)$ is a critical pair, applying the definition to paths with $\rho(t)\equiv1$ gives criticality of $h$. The same restriction to metric paths in $[h]$ proves the converse for conformal criticality. This completes the proof of \cref{thm:critical-equivalence}.

\begin{remark}
    At index zero, the normalized Steklov eigenvalue vanishes identically, both for metrics and for metric--density pairs. The criticality equivalence is therefore immediate at this index; the theorem addresses the nontrivial cases at positive indices.
\end{remark}

\section*{Acknowledgments}
The authors acknowledge the use of AI tools for English-language editing, manuscript polishing, and assistance with mathematical proofs. They take full responsibility for the mathematical content, arguments, and final version of the manuscript.

\bibliographystyle{CY-StekGap-261011}
\bibliography{CY-StekGap-261011}

\vspace{1cm}

\end{document}